\documentclass[11pt,a4paper,reqno]{amsart}
\usepackage[T1]{fontenc}
\usepackage{lmodern}
\usepackage[hmargin=24mm,top=24mm,bottom=24mm,headheight=14pt,headsep=11pt]{geometry}
\usepackage{amssymb,mathtools}
\usepackage[bookmarksnumbered,pagebackref,colorlinks=true,allcolors=blue]{hyperref}
\renewcommand{\href}[3][]{#3}

\theoremstyle{plain}
\newtheorem{theorem}{Theorem}[section]
\newtheorem{lemma}{Lemma}[section]
\newtheorem{proposition}[lemma]{Proposition}
\theoremstyle{remark}

\numberwithin{equation}{section}

\newcommand{\ddc}{i\partial\bar\partial}
\newcommand{\R}{\mathbb R}
\newcommand{\C}{\mathbb C}
\newcommand{\Id}{\mathrm{Id}}
\DeclareMathOperator{\osc}{osc}

\DeclareMathOperator{\tr}{tr}
\DeclareMathOperator{\diag}{diag}
\DeclareMathOperator{\diam}{diam}

\allowdisplaybreaks[2]
\newcommand{\paperlayout}{%
  \setlength{\parskip}{0pt plus .5pt}%
  \setlength{\abovedisplayskip}{7pt plus 2pt minus 2pt}%
  \setlength{\belowdisplayskip}{7pt plus 2pt minus 2pt}%
  \setlength{\abovedisplayshortskip}{3pt plus 2pt minus 1pt}%
  \setlength{\belowdisplayshortskip}{5pt plus 2pt minus 1pt}}

\newenvironment{aiuse}
  {\par\medskip\noindent\textbf{Use of AI tools.}\enspace\ignorespaces}
  {\par\medskip}
\newenvironment{acknowledge}
  {\par\medskip\noindent\textbf{Acknowledgement.}\enspace\ignorespaces}
  {\par\medskip}
\author[X. Jin]{Xishen Jin}
\address{\textnormal{Xishen Jin}, Department of Mathematics, 
  Renmin University of China, 59 ZhongGuanCun Street, Beijing 100872, China}
\email{\href{mailto:jinxishen@ruc.edu.cn}{jinxishen@ruc.edu.cn}}

\author[J. Liu]{Jiawei Liu}
\address{\textnormal{Jiawei Liu}, School of Mathematics and Statistics,
  Nanjing University of Science \& Technology,
  200 Xiaolingwei Street, Nanjing 210094, China}
\email{\href{mailto:jiawei.liu@njust.edu.cn}{jiawei.liu@njust.edu.cn}}

\author[X. Zhang]{Xi Zhang}
\address{\textnormal{Xi Zhang}, School of Mathematics and Statistics,
  Nanjing University of Science \& Technology,
  200 Xiaolingwei Street, Nanjing 210094, China}
\email{\href{mailto:mathzx@njust.edu.cn}{mathzx@njust.edu.cn}}

\title[Complex $k$-Hessian equation]{%
Sharp Hölder estimates for complex $k$-Hessian equations on compact Kähler manifolds}

\makeatletter
\newcommand{\introsubsection}{\@startsection{subsection}{2}\z@
  {.85\baselineskip \@plus .2\baselineskip \@minus .1\baselineskip}
  {.32\baselineskip}{\normalfont\itshape}}
\makeatother

\begin{document}

\begin{abstract}
\fontsize{10}{12.5}\selectfont
We study Hölder regularity for complex $k$-Hessian equations on
compact Kähler $n$-folds, $2\le k\le n$, with a smooth closed
background form in the open $k$-positive cone.
For weak $L^p$ densities with $n/k<p<\infty$ and $p\ne p_*=(n-1)/(k-1)$,
the optimal Hölder exponent is
\[
 \min\left\{2-\frac{2n}{kp},\,\frac2k\left(1-\frac1p\right)\right\}.
\]
For the Monge--Ampère equation, this gives $2(p-1)/(np)$ for every
finite $p>1$. At $p=p_*$ with $k<n$, we prove a logarithmic modulus
of continuity and construct $L^p$ densities for which the common
Hölder exponent fails.

We also consider the nonnegative density with $L^\infty$ bound. When $k\ge3$, we prove sharp $C^{0,2/k}$ regularity. 
When $k=2$, we obtain the modulus $Cr\sqrt{\log(e/r)}$ and, if the
density is bounded away from zero, $C^{1,\alpha}$-regularity.
For $k=2$, we also prove Lipschitz continuity when $[\chi]$ is a
Kähler class and $\chi_u\ge0$, even if the density vanishes.
For the complex Monge--Ampère equation, the $C^{1,\alpha}$ assertion
in Chen-Cheng's Conjecture~1.1 \cite{CC} thus holds in dimension
two and fails in every higher dimension.
\end{abstract}

\maketitle
\paperlayout

\section{Introduction}

Let $(X,\omega)$ be a connected compact Kähler manifold of complex
dimension $n$, with $dV=\omega^n$ and $\int_XdV=1$. For $2\le k\le n$,
fix a smooth closed real $(1,1)$-form $\chi$ in the open cone
$\Gamma_k(\omega)$, that is the first $k$ elementary symmetric functions
$\sigma_j$ of its eigenvalues relative to $\omega$ are positive. Write $dd^c=\ddc$ and
$\chi_u=\chi+dd^cu$. We consider the normalized complex $k$-Hessian equation
\begin{equation}\label{equation}
 \chi_u^k\wedge\omega^{n-k}=f\,dV,\qquad \min_Xu=0,
 \qquad f\ge0,\qquad \int_X f\,dV=V_k:=\int_X\chi^k\wedge\omega^{n-k}.
\end{equation}
For smooth solutions, the last identity follows from Stokes' theorem.
We call a continuous function $u$ $l$-admissible if every $C^2$ upper
test $\phi$ satisfies $\chi_\phi\in\overline\Gamma_l(\omega)$ at the
point of contact. Throughout this paper, we work with the continuous $k$-admissible solution of \eqref{equation}, whose existence and uniqueness are recalled in Sections~\ref{weak-forms} and~\ref{initial}.

When $k=n$, Yau \cite{Yau} solved the complex Monge--Ampère equation for smooth positive densities.
Ko{\l}odziej
\cite{Kol,KolHolder} proved boundedness and later Hölder continuity
for $L^p$ densities with $p>1$. A key step in this approach is to regularize the potential while controlling the loss of positivity. Then the stability estimates turn the approximation error into a bound on the oscillation of the solution (see Dinew-Zhang \cite{DZ} for stability results).
Demailly-Dinew-Guedj-Pham Hoang Hiep-Ko{\l}odziej-Zeriahi
\cite[Theorem A]{DDGHKZ} combined these ideas to obtain every
Hölder exponent below $2/(1+nq)$, where $q=p/(p-1)$. Lu-Phung-Tô \cite{LPT} proved
the same range on compact Hermitian manifolds. More recently,
Hu-Zhou \cite[Theorem 1.1]{HZ} used a twisted Kähler--Ricci flow
to obtain every exponent below $2/(nq)$ on compact Kähler manifolds.

When $1<k<n$, B{\l}ocki
\cite{Bl} developed the local theory of weak solutions.
On compact Kähler manifolds with $\chi=\omega$, Dinew-Ko{\l}odziej \cite{DK1,DK} proved a priori estimates and solvability
for $p>n/k$, and Lu-Nguyen \cite{LN} developed the corresponding
pluripotential theory. For $f\in L^p$, Dinew-Pli\'s-Zhang
\cite[Question 4.5 and Example 4.6]{DPZ} asked for the optimal
regularity and constructed examples on $\mathbb P^{n-1}\times\mathbb P^1$
excluding exponents above $2/(kq)$.

For $f\in L^p$ with $p>n/k$, under nonnegative holomorphic bisectional curvature, Cheng-Xu \cite{CX} obtained Hölder continuity by a geometric
sup-convolution. Xu \cite{Xu} removed the curvature restriction
and also treated compact Hermitian manifolds. Xu first smooths the potential
by the Chern heat flow and then takes an envelope to restore
admissibility. His stability estimate uses the auxiliary Monge--Ampère
equation of Guo-Phong-Tong \cite{GPT}.
Xu \cite[Corollary 1.1]{Xu} obtained
every Hölder exponent below $2(kp-n)/(kp(n+1)-n)$.
In this paper, we use his estimates and the smooth existence theorem of
Sz\'ekelyhidi \cite{Sz} as our starting point.

These lead to a natural question: how much H\"older regularity does an $L^p$ bound on the
density of a complex Hessian equation imply?
The answer depends on how the density concentrates.
Radial concentration near a point \cite{Cha}
and anisotropic concentration in one complex direction
\cite[Example~4.6]{DPZ} give rise to two competing exponents. For finite $p$, we show that the smaller exponent is attained whenever the two differ. When they coincide, however, even a strong $L^p$ bound may fail to give the endpoint.

\introsubsection{The complex \texorpdfstring{$k$}{k}-Hessian equation for finite \texorpdfstring{$p$}{p}}

Fix $n/k<p<\infty$ and let $q=p/(p-1)$. In flat coordinates $z=(z_1,z')\in\C^n$,
consider the two local potentials
\[
            |z|^\alpha,\qquad |z_1|^\alpha(1+|z'|^2),\qquad 0<\alpha<2.
\]
Away from their singular sets, their $k$-Hessian densities are
comparable near the origin to $|z|^{k\alpha-2k}$ and
$|z_1|^{k\alpha-2}$, respectively. In the first example, all eigenvalues have the same order; in the second, one eigenvalue has order $|z_1|^{\alpha-2}$ while the others have order $|z_1|^\alpha$. In polar coordinates, local $L^p$ integrability
of the two densities reduces to the convergence of the integrals
\[
 \int_0^1 \rho^{p(k\alpha-2k)+2n-1}\,d\rho,\qquad
 \int_0^1 \rho^{p(k\alpha-2)+1}\,d\rho.
\]
The first converges if $p(k\alpha-2k)>-2n$ and the second if
$p(k\alpha-2)>-2$. Solving for $\alpha$ leads us to define
\begin{equation}\label{exponents}
 \gamma_0=2-\frac{2n}{kp},\qquad
 \gamma_1=\frac2k\left(1-\frac1p\right),\qquad
 \alpha_p=\min\{\gamma_0,\gamma_1\},\qquad
 p_*=\frac{n-1}{k-1}.
\end{equation}
Since $\gamma_0-\gamma_1=2(k-1)(p-p_*)/(kp)$, the point model determines $\alpha_p$ below $p_*$, while the hypersurface model determines it above $p_*$.

When $\alpha=\gamma_0$ in the first model and $\alpha=\gamma_1$ in the second, the densities have orders $|z|^{-2n/p}$ and $|z_1|^{-2/p}$, respectively. Thus, in both models, the densities belong to
$L^{p,\infty}$ but not to $L^p$.
This motivates us to consider weak $L^p$ densities.

For a Borel set $A$, write $|A|=\int_A dV$. We measure the weak $L^p$ size of a nonnegative density $f$ by
\[
 [f]_p=\sup_{|A|>0}|A|^{-1/q}\int_A f\,dV.
\]
For the decreasing rearrangement $f^*$, put
$f^{**}(t)=t^{-1}\int_0^t f^*(s)\,ds$. The standard weak $L^p$
norm comparison \cite[Chapter~1]{Graf} gives
\[
 \|f\|_{p,\infty}:=\sup_{0<t<1}t^{1/p}f^*(t)
 \le [f]_p=\sup_{0<t\le1}t^{1/p}f^{**}(t)
 \le q\|f\|_{p,\infty}.
\]
By Hölder's inequality, $[f]_p\le\|f\|_p$.

Our first theorem reaches the endpoint $\alpha_p$ for weak $L^p$ densities whenever the two exponents differ.

\begin{theorem}\label{regular}
If $n/k<p<\infty$, $p\ne p_*$ and $[f]_p\le K$, then
\[
 \|u\|_{C^{0,\alpha_p}(X)}\le C(X,\omega,\chi,k,p,K).
\]
For each fixed pair $(\omega,\chi)$ and each $\alpha\in(\alpha_p,1]$,
there is a continuous $k$-admissible solution with $f\in L^p$ and
$u\notin C^{0,\alpha}(X)$.
\end{theorem}

We note that Nicholas McCleerey \cite{McC} also announced the case of $C^{0,\alpha}$-regularity with $\alpha\in (0,\alpha_p$) for $\chi=\omega$ in his lecture at the Fields Institute on 12 November 2026.

\introsubsection{The critical case \texorpdfstring{$p=p_*$}{p = p*}}

When $k<n$, the two exponents coincide at $p_*=(n-1)/(k-1)>n/k$, with common value $\gamma_*=2(n-k)/(k(n-1))$. At $p=p_*$, these examples rule out any H\"older
exponent greater than $\gamma_*$, but they do not
settle the case of equality.
We show that the endpoint estimate fails even for
$f\in L^{p_*}$.

To measure how the decay of the distribution of $f$ affects this
factor, we use the Lorentz quasi-norms
\[
 \|f\|_{p,s}^s=\int_0^1\big(t^{1/p}f^*(t)\big)^s\,\frac{dt}{t},
 \qquad 0<s<\infty.
\]
In particular, $L^{p,p}=L^p$. For $0<r=d_\omega(x,y)\le1$, put
$L_r=\log(e/r)$. We say that condition \hypertarget{hypH}{(H)} holds if $n\ge2k+2$,
or if $n=2k+1$ and either $(X,\omega)$ is a flat complex torus
or $u$ is $(k+1)$-admissible.

\begin{theorem}\label{critical}
Let $2\le k<n$ and $p=p_*$.
\begin{enumerate}
\item If $\|f\|_p\le K$ and $0<r\le1$, then
\begin{equation}\label{critmod}
 |u(x)-u(y)|\le C r^{\gamma_*}L_r^\kappa,\qquad
 \kappa=
 \begin{cases}
  1-1/(kp),&\text{under (H)},\\
  2-1/k-1/(kp),&\text{otherwise}.
 \end{cases}
\end{equation}
Under \hyperlink{hypH}{(H)}, the Lorentz bound $\|f\|_{p,1/k}\le K$ gives
$[u]_{C^{0,\gamma_*}}\le C$.
The constant depends only on $X,\omega,\chi,k,K$.
\item For every such pair $(\omega,\chi)$, there exists a continuous
$k$-admissible solution with
\begin{equation}\label{notpower}
 f\in L^p,\qquad u\notin C^{0,\gamma_*}(X).
\end{equation}
More precisely, for each $1/(k-1)<s\le\infty$, there is a continuous
$k$-admissible solution with density in $L^{p,s}$ for which
\begin{equation}\label{bad}
 \limsup_{d_\omega(x,y)\to0}
 \frac{|u(x)-u(y)|}{r^{\gamma_*}L_r^\eta}=+\infty
 \quad\text{for every }\ \eta<\beta_s=\frac{k-1-1/s}{k}.
\end{equation}
We use $1/\infty=0$. Taking $s=p$ gives \eqref{notpower}.
\end{enumerate}
\end{theorem}

For $3\le k<n$, even $L^{p_*,1}$ may fail to give the pure power.
For $L^{p_*}$ data, \eqref{critmod} gives every $\alpha<\gamma_*$,
while \eqref{notpower} excludes equality. The optimal logarithmic
exponent remains open. The gap between \eqref{critmod} and
\eqref{bad} at $s=p_*$ is $1/k$ under \hyperlink{hypH}{(H)} and
$1$ otherwise.

\introsubsection{Bounded densities \texorpdfstring{$(p=\infty)$}{(p = infinity)}}

As $p\to\infty$, $\alpha_p$ tends to $2/k$, but the constant
in Theorem~\ref{regular} depends on $p$. For $k=2$, the limiting
exponent is one and the endpoint question concerns Lipschitz continuity.

Fix $0<R<\min\{1,\operatorname{inj}_\omega(X)\}$. For $k=2$, let
\[\mu(t)=\operatorname*{ess\,sup}_{d_\omega(x,y)<t}
    |\sqrt{f(x)}-\sqrt{f(y)}|.
\]

\begin{theorem}\label{bounded}
Suppose $f\in L^\infty(X)$ and $0\le f\le K$ almost everywhere.
\begin{enumerate}
\item The case $k=2$:
\begin{enumerate}
    \item[(1.a)] For $0<r=d_\omega(x,y)\le R$, we have
    \begin{equation}\label{square-mod}
 |u(x)-u(y)|\le C r\left(1+\int_r^R\mu(t)^2\,\frac{dt}{t}\right)^{1/2}
 \le C' r\sqrt{\log(eR/r)} .
\end{equation}
\item[(1.b)] If $[\chi]>0$ and $\chi_u\geq 0$, then 
\[
 \sup_{x\ne y}\frac{|u(x)-u(y)|}{d_\omega(x,y)}
       \le C(X,\omega,\chi,K).
\]
In particular, on a Kähler surface, both hypotheses hold automatically
for the complex Monge--Ampère equation.
\item[(1.c)] If $f\ge\lambda>0$ almost everywhere, then there exists $\theta\in(0,1)$ such that
\begin{equation}\label{gradient}
 \|u\|_{C^{1,\theta}(X)}\le C .
\end{equation}
The constants in \eqref{square-mod} depend on $X,\omega,\chi,K,R$.
In \eqref{gradient}, $C$ and $\theta$ depend only on $X,\omega,\chi,K,\lambda$.
\end{enumerate}
\item The case $3\le k\le n$: We have
\begin{equation}\label{boundpower}
 \|u\|_{C^{0,2/k}(X)}\le C(X,\omega,\chi,k,K).
\end{equation}
For each $2/k<\alpha\le1$, there is a continuous
$k$-admissible solution on $X$ with
$0<\operatorname*{ess\,inf}_X f\le\|f\|_\infty<\infty$
and $u\notin C^{0,\alpha}(X)$.
\end{enumerate}
\end{theorem}


In the case $\chi=\omega$, we note that the modulus $r\sqrt{\log(1/r)}$ for $k=2$ and $C^{0,2/k}$-estimate for $k\geq 3$ in Theorem \ref{bounded} were also announced by Nicholas McCleerey \cite{McC} in his lecture at the Fields Institute on 12 November 2026.

\introsubsection{The complex Monge--Ampère equation}

When $k=n$, the form $\chi$ is Kähler and \eqref{equation} reads
$\chi_u^n=f\,\omega^n$. Since $p_*=1$, only the second exponent
in \eqref{exponents} occurs. For every $1<p<\infty$,
Theorem~\ref{regular} gives
\[
 [f]_p\le K \quad\Longrightarrow\quad
 \|u\|_{C^{0,\alpha_p}(X)}\le C(X,\omega,\chi,p,K),
       \qquad \alpha_p=\frac{2(p-1)}{np}.
\]
This attains the supremum of the exponents in the estimate of
Hu-Zhou \cite{HZ}, even for weak $L^p$ data.

For $\chi=\omega$ and $f=e^F$, Chen-Cheng \cite[Theorem 1.1]{CC}
proved $L^a$ gradient estimates for every finite $a$ when $F$ is continuous.
In dimension two, their bounds are independent of the modulus of
continuity of $F$. They also obtained a uniform gradient bound under
a square Dini condition on $F$.

Chen-Cheng \cite[Conjecture 1.1]{CC} asked whether a bound on
$\|F\|_\infty$ alone gives a $C^{1,\alpha}$ estimate for some
$\alpha>0$. Since this bound is equivalent to upper and positive lower bounds on $f$, The statements (1.c) and (2) in Theorem~\ref{bounded} settle this question: in dimension two, \eqref{gradient} gives the desired estimate, whereas in every dimension $n\ge3$, the examples in Theorem~\ref{bounded}(2) fail to be Lipschitz.

The rest of the paper is organized as follows. In Section~\ref{local}, we establish a local comparison estimate
on planar slices. In Section~\ref{global}, we construct the
comparison functions and prove the estimates in
Theorems~\ref{regular} and~\ref{critical}(1).

In Section~\ref{kernels}, we derive trace estimates using radial
kernels. In Section~\ref{trace-results}, we apply these estimates
to prove (1.a), (1.c) and (2) of Theorem \ref{bounded}. In Section~\ref{kahler-class}, we prove the Lipschitz estimate (1.b) of Theorem \ref{bounded}. 

Finally, in Section~\ref{examples}, we prove the sharpness of
the H\"older exponents in Theorems~\ref{regular} and~\ref{bounded}(2)
and construct the counterexamples in Theorem~\ref{critical}(2).



\section{Comparison on planar slices and volume estimates}\label{local}
The local argument measures the height of a difference $v=Q-P$
by the mass of the Hessian of $P$. Its geometric input is an area
condition on the set where $v>0$. We first work on each complex line
in a fixed direction, then combine the resulting estimates in the
remaining variables.

\subsection{An energy estimate on planar slices}
Let $\Omega$ be a coordinate ball of diameter at most $1/2$ in
$\C^n=\C\times\C^d$, $d=n-1$. Write the coordinates as $(z_1,w)$
and set $\beta=dd^c|z|^2$.
We use a Kähler form $\widehat\omega$ with
$c\beta\le\widehat\omega\le C\beta$.
Call a smooth function $P$ locally admissible if
$\lambda_{\widehat\omega}(dd^cP)\in\overline\Gamma_k$.
All volumes in the local estimates are Euclidean.

Let $v=Q-P$ be continuous and put
\[
 E_t=\{v>t\}\cap\Omega,\quad E=E_0\Subset\Omega,\quad
 E_w^{\rm sl}=\{\zeta:(\zeta,w)\in E\}.
\]
For a fixed $0<r<1$, assume
\begin{equation}\label{holes}
 |B_\C(z_1,C_0r)\setminus E_w^{\rm sl}|\ge c_0r^2
          \qquad ((z_1,w)\in E).
\end{equation}
We allow continuous potentials as follows.
Near each compact subset of $E$, assume that smooth locally admissible
$P_i,Q_i$ converge uniformly to $P,Q$ and satisfy
\begin{equation}\label{localmass}
 \limsup_i\int \vartheta\,(dd^cP_i)^k\wedge\widehat\omega^{n-k}
 \le\int \vartheta f_0\,dV_{\rm Euc}\qquad(0\le\vartheta\in C^\infty_c)
\end{equation}
there. Here $f_0\ge0$ is locally integrable, and we set
$M(U)=\int_U f_0\,dV_{\rm Euc}$.
We will use either $\widehat\omega=\omega$ or $\widehat\omega=\beta$.

Fix $t\ge0$ and $a>0$.
Let $U$ be $E_{t+a/2}$ or one of its connected components.
For nonempty $U$, put
\begin{equation}\label{levels}
 D=\diam U,\quad F=U\cap E_{t+a},\qquad
 A(w)=|\{\zeta:(\zeta,w)\in F\}|.
\end{equation}

\begin{lemma}\label{energy-lemma}
Let $\Phi=\Phi(w)$ be smooth near $\overline U$ and
$-1\le\Phi\le0$ there. Put $\theta=dd^c\Phi$ and
$J=\sigma_{k-1}(\beta_w^{-1}dd_w^c\Phi)$ in the $w$ variables.
Assume that $\Phi$ is locally admissible and $J\ge0$. Suppose the form
$\Theta=\theta^{k-1}\wedge\widehat\omega^{n-k}$ satisfies
\begin{equation}\label{direction}
 i\partial Z\wedge\bar\partial Z\wedge\Theta
 \ge c J(w)|\nabla_{z_1}Z|^2\,dV_{\rm Euc}
\end{equation}
for every smooth real $Z$. Then, for $1<h<\infty$,
\begin{equation}\label{slicetest}
 a^k\int J(w) A(w)^{1/h}\,dV_w\le C_h r^{2/h}M(U).
\end{equation}
\end{lemma}
\begin{proof}
We have $v=t+a/2$ on $\partial U$, so $\overline U\Subset E$.
Choose the approximants in \eqref{localmass} near $\overline U$.
Write $\widetilde v=Q_i-P_i-t$ and take $i$ large enough that
$|\widetilde v-(v-t)|<a/64$ on $\overline U$. Set
\[
 W=\frac{P_i+Q_i-t-3a/4}{2}+\frac a{32}\Phi,\qquad
 U_1=U\cap\{\widetilde v>7a/8\}.
\]
Since $-1\le\Phi\le0$ and the approximation error is less than $a/64$,
the three levels $3a/4,7a/8,a$ give
\[
 U_1\subset U\cap\{W>P_i\}\subset
 K_U=\overline U\cap\{v\ge t+11a/16\}\Subset U .
\]
Let $\vartheta$ be a smooth cutoff in $U$ equal to one on $K_U$.
Apply the comparison principle \cite[Theorem 1.4]{DK1} to $P_i,W$.
The mixed terms in $(dd^c W)^k\wedge\widehat\omega^{n-k}$ are
nonnegative by G{\aa}rding's inequality \cite{G}. Keeping the term
with one factor $dd^cP_i$ and $k-1$ factors $\theta$, whose coefficient
is $(k/2)(a/32)^{k-1}$, gives
\begin{equation}\label{mixedtest}
 \int_{U_1}dd^cP_i\wedge\Theta\le C a^{1-k}M_i,\qquad
 M_i=\int_U\vartheta(dd^cP_i)^k\wedge\widehat\omega^{n-k}.
\end{equation}

Let $Z=\min\{a/16,(\widetilde v-7a/8)_+\}$ on $U$ and extend
it by zero. Then $Z$ is Lipschitz with compact support in $U$.
On $F$, we have $\widetilde v>63a/64>7a/8+a/16$, so $Z=a/16$.
The chain rule gives, almost everywhere,
\[
 \partial Z=\mathbf 1_{\{7a/8<\widetilde v<15a/16\}}
                         \partial\widetilde v\qquad\text{in }U.
\]
Since $\theta$ and $\widehat\omega$ are closed, $d\Theta=0$.
Using \eqref{direction} and integration by parts, we obtain
\begin{align}
 c\int_U J|\nabla_{z_1}Z|^2\,dV_{\rm Euc}
 &\le\int_U i\partial Z\wedge\bar\partial Z\wedge\Theta\notag\\
 &=\int_U i\partial Z\wedge\bar\partial\widetilde v\wedge\Theta\notag\\
 &=\int_U Z\,dd^c(P_i-Q_i)\wedge\Theta\notag\\
 &\le (a/16)\int_{U_1}dd^cP_i\wedge\Theta
 \le C a^{2-k}M_i.\label{energy}
\end{align}
The first equality follows from the chain rule for $Z$.
The last line uses $dd^cQ_i\wedge\Theta\ge0$ and \eqref{mixedtest}.

On each slice, cover $\{Z>0\}$ by disks of radius $C_0r$
centered there, with bounded overlap \cite[Theorem~1.27]{EG}.
By \eqref{holes}, $Z$ vanishes on a fixed fraction of each disk.
Summing the rescaled Sobolev--Poincaré inequality
\cite[Sections~5.6 and~5.8]{Ev} and using $Z=a/16$ on $F$ gives
\[
 (a/16)^2 A(w)^{1/h}\le C_h r^{2/h}\int_\C|\nabla_{z_1}Z|^2 .
\]
Integrate against $J$, use \eqref{energy}, and take the upper limit
by \eqref{localmass}.
\end{proof}

\subsection{One volume estimate for all exponents}
We now choose the tangential test $\Phi$ and estimate the volume of
$F$ in \eqref{levels}. The relevant conjugate exponents are
\begin{equation}\label{symbols}
 \frac1b=\frac{n-k}{n-1},\qquad b'=\frac{n-1}{k-1}=p_* .
\end{equation}
Here $b=\infty$ for $k=n$. Write $N=2n$ for the real dimension.
Assume that $\widehat\omega$ is sufficiently close to $\beta$ on
$\Omega$, with smallness depending only on $n,k$. Put
\begin{equation}\label{loss}
 \lambda_0=
 \begin{cases}
  0,&n\ge2k+2\text{ or }(n=2k+1,\ \widehat\omega=\beta),\\
  k-1,&\text{otherwise}.
 \end{cases}
\end{equation}
\begin{lemma}\label{volume}
For $1<\ell<b$, put $\lambda_\ell=0$. For $\ell=b<\infty$, put
$\lambda_\ell=\lambda_0$. With the notation of \eqref{levels}, if $|F|>0$, then
\begin{equation}\label{localestimate}
 a^k|F|^{1/\ell}\le C_\ell r^{2/\ell}D^{\nu_\ell}
       M(U)\log(e/|F|)^{\lambda_\ell},\qquad
 \nu_\ell=\frac{N-2}{\ell}-(N-2k).
\end{equation}
\end{lemma}
Observe that $\nu_\ell=2d(1/\ell-1/b)\ge0$. The endpoint
$\ell=b$ corresponds to the disappearance of the diameter factor.
\begin{proof}
Translate a point of $U$ to zero and use $w/D$ as tangential coordinates.
For a compact $K\subset B_1\subset\C^d$ with $0<B=|K|\le1$, we construct
a smooth test $-1\le\Phi_0\le0$ on $B_2$ such that
$\Phi(w)=\Phi_0(w/D)$ is admissible near $\overline U$, satisfies
\eqref{direction}, and on a subset of $K$ of measure at least $B/2$,
\begin{equation}\label{tangential}
 J_0=\sigma_{k-1}(\beta_w^{-1}dd^c\Phi_0)
 \ge c B^{-1/b'}\log(e/B)^{-m}.
\end{equation}
We take $m=k-1$ except when $\ell=b<\infty$ and $\lambda_0=0$,
where we need $m=0$.

For $m=k-1$, we use a Monge--Ampère equation. On a fixed flat torus containing $B_3$, take a smooth cutoff
$0\le\xi\le1$ equal to one on $K$ with support of volume at most $2B$.
By Yau's theorem \cite{Yau}, we can solve
\[
 (\beta_w+dd^c\varphi)^d=c_B(1+\xi/B)\beta_w^d,\qquad
 \sup\varphi=0,\qquad c_B\asymp1 .
\]
Tian's exponential integrability theorem \cite[Theorem 1.1]{Skoda} gives
\[
 |\{\varphi<1-L\}|\le C e^{-cL}\le B/2,\qquad
 L=C_1\log(e/B)\ge2 ,
\]
for a fixed large $C_1$. With a regularized maximum that is exact
when the arguments differ by at least one, set
\[
 H=(1-L^{-1})|w|^2+
 L^{-1}\max_{\rm reg}\{|w|^2+\varphi,|w|^2-L\}.
\]
By \cite[Chapter~I, Lemma~5.18]{Dem}, $H$ is smooth and
plurisubharmonic with bounded oscillation on $B_2$.
Shift and rescale $H$ to obtain $\Phi_0$ in $[-1,0]$.
On $K\cap\{\varphi\ge1-L\}$, of measure at least $B/2$, we have
$H=|w|^2+\varphi/L$. The eigenvalues $\mu$ of $dd^c\Phi_0$ satisfy
\[
 \frac{\sigma_{k-1}(\mu)}{\binom d{k-1}}
 \ge \sigma_d(\mu)^{(k-1)/d}\ge c L^{1-k}B^{-1/b'}
\]
by Maclaurin's inequality and the equation. This gives
\eqref{tangential}, including $k=n$. For this plurisubharmonic
test, \eqref{direction} follows from $\widehat\omega\ge c\beta$
by diagonalizing $dd_w^c\Phi$ in the flat metric.

For $m=0$, we have $\lambda_0=0$ and $d\ge2k$. Put $M=2d$.
We use a real Hessian of order $j_0=2k$ for $d>2k$ and
$j_0=2k-1$ for $d=2k$. In both cases, $j_0<M/2$.
On a fixed real ball $\mathcal B$ containing $B_2$, choose a
smooth $0<g\le2$ with $g\ge1$ on $K$ and $\int_{\mathcal B}g\le CB$.
Let $v$ be the admissible solution of $\sigma_{j_0}(D^2v)=g$ with zero
boundary data \cite[Theorem~3]{CNS}. Since every ball of radius $s$
has $g$-mass at most $C\min(B,s^M)$ and $2j_0<M$, the Wolff potential
bound \cite[Theorem~5.3, (5.1)]{NV} for $-v$, split at $s=B^{1/M}$,
gives $\|v\|_\infty\le C B^{2/M}$. A fixed positive multiple of
$B^{-2/M}v$ therefore gives a test $\Phi_0$ in $[-1,0]$ with
$\sigma_{j_0}(D^2\Phi_0)\ge cB^{-2j_0/M}$ on $K$.

To pass from the real Hessian to the complex one, we need an
identity for duplicated eigenvalues. For a real tuple $\lambda$
of length $d$, put $a_i=\sigma_i(\lambda)$,
$L=(\lambda,\lambda)$, and $\sigma_0=1$. For a subset $S$ of the
indices, define $\lambda_S=\prod_{i\in S}\lambda_i$ and let $L_S$
be $L$ with both copies of those entries removed. For $j=2h$ or
$2h-1$, $1\le h\le d$, we have
\begin{equation}\label{double-coeff}
 \begin{aligned}
 a_{\lceil j/2\rceil}a_{\lfloor j/2\rfloor}
 &=\sum_{s=0}^{\lfloor j/2\rfloor}c_{j,s}
       \sum_{|S|=s}\lambda_S^2\,\sigma_{j-2s}(L_S),\\
 c_{j,s}&=\frac1{2\pi}\int_0^{2\pi}
       \cos^{2h-2s}t\,\sin^{2s}t\,dt>0 .
 \end{aligned}
\end{equation}
Take the coefficient of $x^j$ in
$\prod_i(1+x e^{it}\lambda_i)(1+x e^{-it}\lambda_i)$.
Its angular average is $a_h^2$ for $j=2h$. For $j=2h-1$, average
after multiplying by $\cos t$. The two Fourier coefficients of
orders $\pm1$ are both $a_h a_{h-1}$. Alternatively, write each
pair as $(1+x\lambda_i\cos t)^2+x^2\lambda_i^2\sin^2t$
and select the second summand at precisely the indices of $S$.
This gives the right side of \eqref{double-coeff}.

For $L\in\Gamma_j$ and $2s<j$, the deletion property
\cite[(2.2)]{KN} gives $\sigma_{j-2s}(L_S)>0$.
Thus the $s=0$ term gives a lower bound
$c_{j,0}\sigma_j(L)$. For $L\in\Gamma_{2h-1}$, apply the odd
identities of orders $1,3,\ldots,2h-1$ successively to obtain
$a_1,\dots,a_h>0$. For $L\in\Gamma_{2h}$, the even identity gives
$a_h\ge c\,\sigma_{2h}(L)^{1/2}$ and
$\sum_{|S|=h}|\lambda_S|\le C_{d,h}a_h$. For the second inequality, keep
$s=h$ and apply Cauchy--Schwarz.

For a real symmetric matrix $A$ and the complex structure $\mathcal J$, put
$A_0=(A+\mathcal J^*A\mathcal J)/2$. If $A=D^2P$ and
$\xi\in\R^{2d}$ corresponds to $Z\in\C^d$, then
\[
 A_0[\xi,\xi]=\tfrac12\big(D^2P[\xi,\xi]+D^2P[\mathcal J\xi,\mathcal J\xi]\big)
 =2\sum_{i,j}P_{i\bar j}Z_i\overline Z_j .
\]
Thus $A_0$ has the doubled spectrum $L$ with $\lambda$ equal to
twice the complex Hessian spectrum. If $A$ lies in the open real $j$-cone,
orthogonal invariance and concavity of $\sigma_j^{1/j}$ \cite{G} give
$\sigma_j(A_0)\ge\sigma_j(A)$ and $A_0$ stays in $\Gamma_j$.
For our real test $A=D^2\Phi_0$, we have $L\in\Gamma_{j_0}$
with $j_0\ge2k-1$. Hence $\lambda\in\Gamma_k$ and, on $K$,
\[
 J_0\ge c\,\sigma_{2k-2}(L)^{1/2}
 \ge c'\,\sigma_{j_0}(A)^{(k-1)/j_0}\ge c''B^{-(k-1)/d}
\]
by Maclaurin's inequality. This proves \eqref{tangential} with $m=0$.
We check admissibility and \eqref{direction}.
Write $g$ for the matrix of $\widehat\omega$.
In a $g$-orthonormal frame starting with the normalized $z_1$ direction,
$\theta$ has zero first row and column.
Its remaining eigenvalues are computed in the metric
\[
 G=g_{w\bar w}-g_{w\bar1}g_{1\bar1}^{-1}g_{1\bar w}.
\]
Indeed, the orthogonal lift of $v\in\C^d$ has squared norm $v^*Gv$.
For $j_0=2k-1$, we have $G=\Id$ by \eqref{loss}.
For $j_0=2k$, we diagonalize $dd^c_w\Phi$ in a Euclidean unitary frame.
For $1\le j\le k$, the complementary minor identity gives
\begin{align*}
 \sigma_j(G^{-1}\diag\lambda)
 &=\sum_{|I|=j}\lambda_I\,\frac{\det G_{I^c,I^c}}{\det G},\\
 |\sigma_j(G^{-1}\diag\lambda)-\sigma_j(\lambda)|
 &\le C\|G-\Id\|\sum_{|I|=j}|\lambda_I|
 \le C'\|G-\Id\|\sigma_j(\lambda).
\end{align*}
The last inequality uses \eqref{double-coeff} at order $2j$.
Thus all these symmetric functions stay positive and comparable.
To verify \eqref{direction}, let $\mu=(0,\mu_2,\ldots,\mu_n)$ be
the eigenvalues of $\theta$ in the resulting $g$-unitary frame
$e_1,\ldots,e_n$, with $e_1$ parallel to $\partial_{z_1}$.
If $\mu|j$ denotes deletion of the $j$th entry, expansion gives
\[
 \frac{i\partial Z\wedge\bar\partial Z\wedge\Theta}
      {\widehat\omega^n}
 =\frac{(k-1)!(n-k)!}{n!}
   \sum_{j=1}^n \sigma_{k-1}(\mu|j)|e_j Z|^2 .
\]
All coefficients are nonnegative by ellipticity. The first one is
comparable to $J$, and $|e_1 Z|^2$ is comparable to
$|\nabla_{z_1}Z|^2$. This proves the desired inequality.

We now apply Lemma~\ref{energy-lemma} with an arbitrary exponent
$h>1$. Recall the slice areas $A(w)$ and the diameter $D$ from
\eqref{levels}. For $B(t)=|\{w:A(w)>t\}|>0$, put $x=B(t)/D^{2d}\le1$.
Indeed, the projection of $U$ onto the real $2d$ tangential
coordinates lies in a box with side lengths at most $D$.
Choose $K$ inside the rescaled superlevel set with $|K|\ge x/2$.
Using $J(w)=D^{-2(k-1)}J_0(w/D)$ in \eqref{slicetest} gives
\[
 a^k D^{N-2k}t^{1/h}x^{1/b}\log(e/x)^{-m}
 \le C_h r^{2/h} M(U)\qquad (h>1).
\]
For $\ell<b$, we have $x^{1/b}\log(e/x)^{-m}\ge c_\ell x^{1/\ell}$,
also when $b=\infty$. For $\ell=b$, retain the logarithm.
Since $\int_0^1 B(t)\,dt=|F|$, levels with $B(t)\ge|F|/2$ carry at
least half this integral. On these levels, $\log(e/x)\le C\log(e/|F|)$, so
\[
 B(t)\le C_h
 \left(\frac{D^{\nu_\ell}M(U)\log(e/|F|)^{\lambda_\ell}}{a^k}\right)^\ell
 (r^2/t)^{\ell/h}.
\]
Take $h_+>\ell$ for $0<t<r^2$ and $1<h_-<\ell$ for $t\ge r^2$.
Writing $t=r^2\tau$ gives
\[
 \int_0^{r^2}(r^2/t)^{\ell/h_+}\,dt
 +\int_{r^2}^1(r^2/t)^{\ell/h_-}\,dt
 \le r^2\left(\frac1{1-\ell/h_+}+\frac1{\ell/h_--1}\right).
\]
The integral on the retained levels controls $|F|/2$. Taking
the $\ell$th root now gives \eqref{localestimate}.
\end{proof}
\subsection{From volumes to heights}
Recall $\alpha_p,\gamma_0,\gamma_1$ from \eqref{exponents} and put
$q=p/(p-1)$. The distinction between the three cases below is whether
$q$ lies above, below or at the exponent $b$ in \eqref{symbols}.
At equality, $L_r=\log(e/r)$ and $\gamma_*=\alpha_{p_*}$.
\begin{proposition}\label{heights}
In the setting of Lemma~\ref{volume}, let $n/k<p<\infty$.
Suppose $0\in\Omega$, $v(0)\ge\eta s>0$ and, for fixed $\eta,H_0,\delta>0$,
\begin{equation}\label{profile}
 |v(x)-v(y)|\le H_0 s(|x-y|/r)^\delta
 \qquad (x,y\in\Omega,\ |x-y|\le r).
\end{equation}
If $p\ne p_*$ and $M(U)\le K_0|U|^{1/q}$ for all Borel $U\subset\Omega$,
then $s\le C K_0^{1/k}r^{\alpha_p}$.
At $p=p_*$, $k<n$, we have
\[
 s\le C\|f_0\|_p^{1/k}r^{\gamma_*}L_r^{\,1-1/(kp)+\lambda_0/k}.
\]
If $\lambda_0=0$ we also have $s\le C\|f_0\|_{p,1/k}^{1/k}r^{\gamma_*}$.
\end{proposition}

\begin{proof}
Extend $v_+$ by zero. The bound \eqref{profile} persists for the
extension since $E\Subset\Omega$. In particular,
$B_{cr}(0)\subset E_{\eta s/2}$ for a fixed small $c>0$.

Suppose first that $p<p_*$, so $q>b$. Let $\Omega_t$ be the component of
$E_t$ containing zero,
$V(t)=|\Omega_t|$, and $a_0=\eta s/2$.
Choose $h$ with $k/h<1/b-1/q$ and take $0<a\le a_0$ with
$a^hV(a)\ge\frac12\sup_{0<t\le a_0}t^hV(t)$. Comparing at $a/4,a_0$
gives
\[
 V(a/4)\le C_hV(a),\quad Y=V(a)/r^N\ge c,\quad s/a\le C Y^{1/h}.
\]
By \eqref{profile}, balls of radius $\rho=c'r(a/s)^{1/\delta}$
centered in $U=\Omega_{a/2}$ lie in $\Omega_{a/4}$ for small $c'$.
Choose $x_0,x_1\in U$ at distance greater than $D/2$. Connectedness
gives centers at distances $0,3\rho,6\rho,\ldots$ up to $D/2$
from $x_0$, hence at least $D/(6\rho)$ disjoint balls. Thus
\[
 D\rho^{N-1}\le C V(a/4),\qquad
 \frac Dr\le C Y(s/a)^{(N-1)/\delta}
 \le C Y^{1+(N-1)/(h\delta)} .
\]
Take $1<\ell<b$. At $t=0$, we have $\Omega_a\subset F$ and
$M(U)\le K_0 V(a/4)^{1/q}\le C K_0 V(a)^{1/q}$.
With $V(a)=r^N Y$, \eqref{localestimate} yields
\begin{align*}
 s^k&\le C K_0 (s/a)^k r^{2/\ell}D^{\nu_\ell}V(a)^{1/q-1/\ell}\\
 &\le C K_0 r^{2k-N/p}
 Y^{k/h+\nu_\ell(1+(N-1)/(h\delta))+1/q-1/\ell},
\end{align*}
since $2/\ell+\nu_\ell+N(1/q-1/\ell)=2k-N/p$.
As $\ell\uparrow b$, the exponent of $Y$ tends to
$k/h+1/q-1/b<0$. Fixing such an $\ell<b$ proves the claim.

For $p\ge p_*$, we halve the volume of the entire superlevel set.
Put $\mathcal V(t)=|E_t|$, $T_j=2^{-j}$, $t_0=0$ and
$t_{j+1}=t_j+a_j$. Suppose $\mathcal V(t_j)\le T_j$.
If $\mathcal V(t_{j+1})>T_j/2$, apply \eqref{localestimate}
to $U=E_{t_j+a_j/2}$, $F=E_{t_{j+1}}$. Since $D\le1$,
\begin{equation}\label{halving}
 a_j^k\le C_\ell r^{2/\ell} T_j^{-1/\ell}(1+j)^{\lambda_\ell}
       \int_0^{T_j} f_0^*(t)\,dt ,
\end{equation}
extending $f_0$ by zero to volume one. We choose $a_j$ to contradict
this, so $\mathcal V(t_{j+1})\le T_{j+1}$. We may add a positive
constant to $f_0$ and pass to the limit.

For $p>p_*$, we have $q<b$. Choose $1<\ell_-<q<\ell_+<b$ and put
\[
 a_j=C_1 K_0^{1/k}r^{2/(kq)}(T_j/r^2)^{(1/q-1/\ell)/k},
 \qquad \ell=\begin{cases}\ell_-,&T_j\ge r^2,\\ \ell_+,&T_j<r^2.\end{cases}
\]
The integral in \eqref{halving} is at most $K_0T_j^{1/q}$
by rearrangement, so a fixed large $C_1$ suffices. The exponent
of $T_j/r^2$ is negative above the splitting volume $r^2$ and
positive below it. Both geometric sums are controlled by the
terms nearest $r^2$. Since $|E_{t_j}|\to0$, continuity gives
$\eta s\le\sup v\le\sum_j a_j\le C K_0^{1/k}r^{2/(kq)}$.

At $p=p_*$, take $\ell=b=q$ and set
\[
 B_j=T_j^{-1/b}\int_0^{T_j} f_0^*(t)\,dt,\qquad
 a_j=C_1 r^{\gamma_*}(1+j)^{\lambda_0/k}B_j^{1/k}.
\]
Again \eqref{halving} fails for large $C_1$. Stop at the first
$J$ with $T_J<|B_{cr}|$. Then $J\le C L_r$ and the initial ball gives
$\eta s/2\le\sum_{j<J}a_j$. Since $B_j=T_j^{1/p}f_0^{**}(T_j)$
and $f_0^{**}$ is decreasing, the Lorentz norm equivalence
\cite[(1.5)]{EO} gives, for $\sigma=p$ and $\sigma=1/k$,
\[
 \|(B_j)\|_{\ell^\sigma}
 \le C\|t^{1/p}f_0^{**}(t)\|_{L^\sigma((0,1),dt/t)}
 \le C\|f_0\|_{p,\sigma}.
\]
By Hölder's inequality,
$\sum_{j<J}a_j\le C r^{\gamma_*}J^{\lambda_0/k+1-1/(kp)}
\|f_0\|_p^{1/k}$. When $\lambda_0=0$, taking $\sigma=1/k$
directly gives $\sum_{j<J}a_j\le C r^{\gamma_*}\|f_0\|_{p,1/k}^{1/k}$.
\end{proof}

\section{Global estimates for finite \texorpdfstring{$p$}{p}}\label{global}

We apply Proposition~\ref{heights} to a local difference $Q-P$.
The function $P$ will be a multiple of a local potential for $\chi_u$.
To obtain $Q$, we translate this potential in one complex direction and
allow a small adjustment in the translation. Two consecutive large
increments in this direction would violate the growth of the target
modulus. This observation will give the area condition \eqref{holes}.
We choose the direction in Section~\ref{quotient} and verify
admissibility of the comparison in Section~\ref{supports}.

\subsection{Approximation and uniqueness}\label{weak-forms}
Closedness allows us to use local total potentials $U=u+\rho$,
where $dd^c\rho=\chi$. We first record the local approximation result
we use for both $P$ and $Q$.

\begin{lemma}\label{local-approx}
Let $\eta$ be a Kähler metric on a coordinate ball, and let $U$ be
continuous. Suppose the Hessian of every upper test for $U$ belongs
to $\overline\Gamma_l(\eta)$ at the contact point. On smaller balls,
$U$ is a uniform limit of smooth $U_i$ with
$dd^c U_i\in\overline\Gamma_l(\eta)$. For $k\le l$, the measures
$(dd^cU_i)^k\wedge\eta^{n-k}$ converge weakly to a limit depending
only on $U$, for any such uniform approximation.
\end{lemma}

\begin{proof}
By G{\aa}rding's inequality, $U$ satisfies the linear inequalities
of \cite[Definition~2.6 and Remark~2.7]{KN} in the viscosity sense.
For smooth strictly $l$-positive test forms, these are locally
uniformly elliptic, so \cite[Corollary~9.4]{HL} gives the
distributional inequalities.
On smaller balls, use \cite[Proposition~2.9]{KN} and Dini's theorem.
For these decreasing approximants, apply $dd^c$ to the first limit
in \cite[Proposition~3.20]{KN} with $k-1$ Hessian factors and wedge
with $\eta^{n-k}$.
For uniform approximation, pass in any subsequence to errors
$\le4^{-j}$ and add $2\cdot4^{-j}$ to the potentials. This gives
a decreasing sequence with unchanged Hessians.
\end{proof}

For a local total potential, the order $k$ limit is independent of the
choice of $\rho$, since two such potentials differ by a pluriharmonic
function. In particular, local approximation at order $k+1$ does not
require $\chi\in\Gamma_{k+1}(\omega)$.

\begin{lemma}\label{two-forms}
If $\chi\in\Gamma_l(\omega)$, every continuous $l$-admissible
function is a uniform limit of smooth strictly $l$-admissible functions.
For $\chi\in\Gamma_k(\omega)$, the measures
$\chi_u^k\wedge\omega^{n-k}$ are well defined for continuous
$k$-admissible functions, are continuous under uniform convergence
and have mass $V_k$. Two such functions with the same measure
differ by a constant.
\end{lemma}

\begin{proof}
Choose smooth $h_j$ with $u\le h_j\le u+1/j$. The envelopes
$P_{\Gamma_l,\chi}(h_j)$ lie between
$u$ and $h_j$. By \cite[Corollary~1.2 and Theorem~1.3]{Xu}, they
admit smooth admissible approximations. A diagonal sequence scaled
by $1-\epsilon_j\uparrow1$ gives strict admissibility.
Lemma~\ref{local-approx} applied in charts gives the product and its
continuity by diagonal approximation. Its mass follows from Stokes'
theorem. For $k=n$, this is the Bedford--Taylor product \cite{BT}.

Since $\chi$ lies in the open cone and $X$ is compact, fix
\begin{equation}\label{cone-margin}
             \delta_\chi>0\quad\text{with}\quad
             \chi-\delta_\chi\omega\in\Gamma_k(\omega).
\end{equation}
For $k=n$, uniqueness follows from \cite[Theorem~1.1]{BlU}.
For $k<n$, we adapt the induction in \cite[Section~3, (3.1)]{BlU}.
For uniformly bounded smooth admissible approximants $v,w$, put
$h=v-w$. In degree $k$, the resulting estimate is
\[
 \int_X i\partial h\wedge\bar\partial h\wedge\chi^{k-1}\wedge\omega^{n-k}
 \le C\left(\int_X h(\chi_w^k-\chi_v^k)\wedge\omega^{n-k}\right)^{2^{1-k}}.
\]
Indeed, replace the three forms in that argument by
$\chi,\chi_v,\chi_w$ and wedge throughout with $\omega^{n-k}$.
All mixed products used in Cauchy--Schwarz are closed positive
$(n-1,n-1)$-forms by G{\aa}rding's inequality, and all mixed masses
equal $V_k$ by Stokes' theorem. For equal limiting measures, the
right side tends to zero by uniform convergence.
By \eqref{cone-margin} and mixed positivity, the left side dominates
$\delta_\chi^{k-1}\int_X i\partial h\wedge\bar\partial h\wedge\omega^{n-1}$.
The conclusion follows from the Poincaré inequality and connectedness.
\end{proof}

\subsection{Initial regularity and a weight}\label{initial}
For finite $p$, choose $n/k<\widehat p<p$. By the Lorentz
embeddings on a probability space \cite[Sections~1.2 and~1.4]{Graf},
$\|f\|_{\widehat p}\le C[f]_p$ and $L^{p,1/k}\subset L^p$.
For bounded densities, take $\widehat p=2n/k$.

For $k<n$, existence of a bounded solution follows from
\cite[Theorem~1.5]{PSWZ} with $g=f/V_k$. Since zero is admissible,
the reference envelope is zero and its mass is $V_k>0$, so the
class is big.
For $k=n$, apply \cite{Kol} with Kähler form $\chi$
and density $f\,\omega^n/\chi^n$. After normalization, Xu's estimate
\cite[Corollary~1.1 and its proof]{Xu} gives
\begin{equation}\label{initial-holder}
       \|u\|_{C^{0,\alpha_0}(X)}\le C
\end{equation}
for some $\alpha_0>0$, chosen below $\alpha_p$ for finite $p$.
The local regularization in \cite[Proposition~2.9]{KN} shows that
this continuous solution satisfies the upper test condition.
For smooth positive densities, smooth solvability follows from
\cite[Proposition~21]{Sz}, with multiplier one by \eqref{equation}.
Thus, for any smooth positive approximations of mass $V_k$ converging
in $L^{\widehat p}$, the normalized solutions converge uniformly
by \eqref{initial-holder}, compactness and Lemma~\ref{two-forms}.
For finite $p$, we work directly with the limit.

We need a weight whose dependence on $u$ is concave and whose
logarithmic derivative in $u$ can be made large. Fix $a>1$. By
\eqref{initial-holder}, the family of solutions is totally bounded in
$C^0$. Choose a small $\delta>0$ and approximate a finite
$\delta/4$-net by smooth strictly admissible functions to within
$\delta/4$ using Lemma~\ref{two-forms}. Add $\delta/2$ to each of them.
Each $u$ has a reference $\psi$ from this finite set with
\begin{equation}\label{weight}
 t=u-\psi\in[-\delta,0],\qquad F(t)=1+at-t^2/2,\qquad H=e^{a\psi}F(t).
\end{equation}
For $a\delta+\delta^2/2\le1/2$, we have $1/2\le F\le1$ and
$F'=a-t\ge a$. Thus $H$ is uniformly bounded above and away from
zero, and
\[
 H_u/H=F'/F\ge a,\qquad H_\psi/H=a-F'/F\le0,\qquad H_{uu}/H=-1/F .
\]
We use this weight throughout, fixing the finite set after choosing $a$.

\subsection{The metric in the comparison principle}
In Section~\ref{local}, we use $\widehat\omega=\omega$ except for the
following choice at $p=p_*$ in dimension $n=2k+1$. To get
$\lambda_0=0$ in \eqref{loss} under \hyperlink{hypH}{(H)}, we use
the flat form $\beta=dd^c|z|^2$ in normal coordinates. On a flat
torus, we already have $\omega=\beta$. In the other case, $u$ is
$(k+1)$-admissible. The extra order allows this change of metric.

For $\lambda\in\Gamma_{j+1}$ in decreasing order, the cone
inequalities \cite[(2.2)--(2.3)]{KN} give
$\sum_{i>j}\lambda_i>0$ and $\lambda_1\cdots\lambda_j\le\sigma_j(\lambda)$.
Thus $|\lambda_i|\le n\lambda_j$ for $i>j$, and
$|\prod_{i\in I}\lambda_i|\le C\sigma_j(\lambda)$ for every $|I|=j$.
By the complementary minor formula used in Lemma~\ref{volume}, a
metric perturbation of size $\epsilon$ changes each $\sigma_j$,
$j\le k$, by at most $C\epsilon\sigma_j$ on $\overline\Gamma_{k+1}$.
Thus admissibility of order $k$ and comparable $k$th densities hold
for every sufficiently close metric. This also applies after congruence
by a matrix close to the identity.

\subsection{Choosing a scale and a direction}\label{quotient}
We prove the finite-$p$ upper bounds in Theorems~\ref{regular} and~\ref{critical}
together. Put $\gamma=\alpha_p$ from \eqref{exponents}. The target
modulus near zero is $W(t)=t^\gamma\log(e/t)^\kappa$, where $\kappa=0$
off the crossing and for the critical Lorentz estimate, and
$\kappa=1-1/(kp)+\lambda_0/k$ for critical $L^p$ data.
Here $\lambda_0$ is the loss in \eqref{loss}, equal to zero under
\hyperlink{hypH}{(H)} and to $k-1$ otherwise. Choose $a$ in \eqref{weight} large as specified
in the penalized comparison below, then fix the net.
Fix $0<\sigma<\alpha_0$. For $m\to\infty$, use the moduli
\[
 W_m(t)=\big(t^{\gamma/m}+\epsilon_m t^{\sigma/m}\big)^m\log(e/t)^\kappa,
 \qquad \epsilon_m>0 .
\]
Writing $D=t\,d/dt$ and $P_m=t^{\gamma/m}/(t^{\gamma/m}+\epsilon_m t^{\sigma/m})$,
we have
\[
 D\log W_m=\sigma+(\gamma-\sigma)P_m-\kappa/L_t,\qquad
 D^2\log W_m=\frac{(\gamma-\sigma)^2}{m}P_m(1-P_m)-\frac{\kappa}{L_t^2}.
\]
Extend $W,W_m$ constantly beyond a fixed $t_0$ with
$\kappa/L_{t_0}\le\sigma/2$. Then $W_m\ge W$ and integration of
the first identity gives $h^\gamma\le W_m(ht)/W_m(t)\le h^{\sigma/2}$
for $0<h\le1$ and $t\le t_0$.

We select a scale using averages on balls. The term with $\epsilon_m$
makes the following quantity finite by \eqref{initial-holder}.
\[
 M_m=\sup_{\substack{x\in X\\0<t\le t_0}}
 \frac{1}{H(x)W_m(t)}
 \left(\frac{1}{|B_t(x)|}\int_{B_t(x)}(u(y)-u(x))_+^m\,dV(y)\right)^{1/m}.
\]
For $d=d_\omega(x,y)<t_0/2$, these averages give
\begin{equation}\label{mean-increment}
 u(y)-u(x)\le (1+o(1))M_m H(x)W_m(d)+Cd^2 ,
\end{equation}
uniformly as $m\to\infty$. Indeed, in normal coordinates at $y$,
$U=u+\rho$ with $dd^c\rho=\chi$ is Euclidean subharmonic on a
uniformly small ball by the metric comparison of the preceding subsection with $j=1$
and Lemma~\ref{local-approx}, since $k\ge2$. Apply the submean
inequality on the Euclidean ball of radius $d/m$. Its average of
$\rho$ differs from $\rho(y)$ by $O(d^2)$, and it lies in
$B_{(1+2/m)d}(x)$. Hölder's inequality on the small ball and the
bounds for $W_m$ give the factor
$(Cm^{2n})^{1/m}(1+2/m)^\gamma=1+o(1)$ in \eqref{mean-increment}.

If the desired estimate fails, take solutions with increments at
distances $\tau_m\downarrow0$ exceeding $mW(\tau_m)$. Choose
$\epsilon_m>0$ with $W_m(\tau_m)\le2W(\tau_m)$. Then $M_m\to\infty$.
Take a ball $B_{t_*}(x_0)$ realizing at least $1-1/m$ of the supremum
and choose $y_0$ in it with
\[
 s=u(y_0)-u(x_0)\ge (1-1/m)M_m H(x_0) W_m(t_*).
\]
The uniform bound on $u$ forces $t_*\to0$.

Take normal coordinates centered at $x_0$ with $y_0=r e_1$.
For any sequence $r\to0$, passing to a subsequence yields a
$\nu\in[\sigma,\gamma]$ with
\begin{equation}\label{regularvariation}
 \frac{W_m(hr)}{W_m(r)}=h^\nu(1+o(1))
\end{equation}
locally uniformly for $h>0$. Indeed, take a subsequence with
$D\log W_m(r)\to\nu$. Since $P_m(1-P_m)\le1/4$, the second
logarithmic derivative tends to zero uniformly on $[cr,Cr]$,
$0<c<C$. Integrating the first derivative from $r$ to $hr$
with respect to $dt/t$ proves \eqref{regularvariation}.

\subsection{Constructing the comparison functions}
In the coordinates just chosen, the metric $dz^*g\,dz$ satisfies
$g(z)=I+O(|z|^2)$ on a fixed ball \cite[Theorem 2.6]{JW}.
After the net is fixed, shrink the chart uniformly so that all the
strict reference forms $\chi_\psi$ also lie in $\Gamma_k(\widehat\omega)$.
Choose a local potential $dd^c\rho=\chi$ with
$\rho(0)=0$, $d\rho(0)=0$ and $\rho(r e_1)=0$.
The last condition is obtained by subtracting
$\rho(r e_1)\operatorname{Re}(z_1^2)/r^2$ after the first two
normalizations, so the smooth bounds remain uniform.
With $\beta=dd^c|z|^2$, set
\begin{equation}\label{split-potential}
 \rho_0=c_0|z|^2,\qquad \rho_1=\rho-\rho_0,\qquad
 dd^c\rho_1=\chi-c_0\beta\in\Gamma_k(\omega)\cap\Gamma_k(\beta).
\end{equation}
Indeed, take $c_0=\delta_\chi/2$. At the center, both metrics agree,
so \eqref{cone-margin}, openness and compactness give the inclusion
on a uniform ball. We use $\rho_0$ to control the boundary and
retain $\rho_1$ in the upper comparison function.
Write $U=u+\rho$ and $\Psi=\psi+\rho$, so that
$dd^cU=\chi_u$ and $dd^c\Psi=\chi_\psi$. Since
$t_*\ge d_\omega(0,r e_1)=r(1+O(r^2))$, monotonicity and the bound
on $D\log W_m$ give $W_m(t_*)\ge(1-o(1))W_m(r)$. Hence the chosen
increment $s=u(r e_1)-u(0)$ satisfies $s/W_m(r)\to\infty$. In particular,
$s\to0$ by \eqref{initial-holder} and $r/s\to0$ since $\gamma<1$.
For any fixed $D$ and $d_\omega(z,y)\le Dr$, \eqref{mean-increment}
gives
\begin{equation}\label{relative}
 \frac{u(y)-u(z)}s\le
 (1+o(1))\frac{H(z)}{H(0)}\frac{W_m(d_\omega(z,y))}{W_m(r)}
 +C\,d_\omega(z,y)^2/s .
\end{equation}
For $d_\omega(z,y)\le r$, this also bounds the absolute increment
by $Cs(d_\omega(z,y)/r)^{\sigma/2}$, by interchanging $z,y$ and
using $r^2/s\to0$. We use a fixed small ball $B_{3R}$ in the chart.
In the estimates below, $o(1)$ refers to this sequence with $R$ fixed.
We cancel the linear variation of the reference by choosing a
complex linear $\zeta$ with $d\operatorname{Re}\zeta=d\psi(0)$.
Recall $t=u-\psi$ and $F,H$ from \eqref{weight}. Put
\begin{align*}
 h(z)&=e^{-a\zeta(z)/\nu},&
 D_0&=\psi(z)-\psi(0)-\operatorname{Re}\zeta(z),\\
 c&=F'(t(0))/F(t(0)),& x'&=t(z)-t(0).
\end{align*}
Define
\begin{align*}
 A(z)&=e^{aD_0}F(t(z))/F(t(0))
       =\frac{H(z)}{H(0)}|h(z)|^\nu ,\\
 B(z)&=1+c(U(z)-U(0))-(c-a)(\Psi(z)-\Psi(0))\\
     &\quad -a\operatorname{Re}\zeta(z)-a\rho_1(z)\\
     &=1+cx'+aD_0+a\rho_0(z).
\end{align*}
For small $R$, we have $1/2\le |h|\le2$ and $1/4\le A\le4$ on $B_R$.
Write $C_a$ for constants depending on $a$ and $C_\psi$ when the
choice of the finite family also matters. The exact quadratic
remainder of $F$ gives
\begin{align*}
 B-A&=a\rho_0+1+aD_0-e^{aD_0}+cx'(1-e^{aD_0})
                         +e^{aD_0}(x')^2/(2F(t(0)))\\
 &\ge ac_0|z|^2+\tfrac18(x')^2-C_\psi|z|^4,\qquad
 |A-1|\le C_a|x'|+C_\psi |z|^2 .
\end{align*}
For the lower bound, $|1+aD_0-e^{aD_0}|\le C_\psi|z|^4$
and $|cx'(1-e^{aD_0})|\le (x')^2/8+C_\psi|z|^4$.
The coefficient $e^{aD_0}/(2F(t(0)))$ is at least $1/4$
after the radius has been decreased.

A fixed translation need not preserve the cone in a varying metric.
We allow the displacement $rh(z)e_1$ to vary by a fraction of $r$,
penalizing the change quadratically. For $z\in\overline B_R$, write
\[
 d=d(z,y)=(y-z)/r-h(z)e_1,\qquad
 \Phi(z,y)=\nu\operatorname{Re}\frac{d_1}{h(z)}+L|d|^2 .
\]
Here $d$ denotes the displacement error in units of $r$. Choose $L$
large as specified below and let
\[
 q_r(z)=\max_{|d|\le1/4}\{U(y)-s\Phi(z,y)\}.
\]
This maximum is continuous in $z$ by using $d$ as the parameter.
All $y$ lie in the coordinate chart for small $r$.
For $|d|\le1/4$, the distance $d_\omega(z,y)$ is comparable to $r$.
By \eqref{relative}, \eqref{regularvariation} and the metric expansion,
\begin{align*}
 \frac{U(y)-U(z)}s
 &\le \frac{H(z)}{H(0)}
       \frac{W_m(d_\omega(z,y))}{W_m(r)}+o(1)\\
 &\le A(z)|e_1+d/h(z)|^\nu+C_0 |z|^2+o(1)\\
 &\le A(z)\left(1+\nu\operatorname{Re}\frac{d_1}{h(z)}\right)
        + C|d|^2+C_0|z|^2+o(1).
\end{align*}
Indeed, the straight segment has length at most
$(1+C(|z|+3r)^2)|y-z|$, and $d_\omega(0,r e_1)=r(1+O(r^2))$.
The constant
$C_0$ is independent of $a$ and the net, since $A\le4$.
The difference of the two linear terms in $d$ costs at most
\[
 C_a |x'||d|+C_\psi |z|^2|d|
 \le \tfrac1{16}(x')^2+C_a'|d|^2+C_\psi'|z|^4 .
\]
The required choice is $ac_0>C_0+6$, uniformly in
$\nu\in[\sigma,\gamma]$.
Next, we fix $L>C+C_a'+2$, then decrease $R$. For every candidate,
\begin{equation}\label{margin}
 \frac{U(y)-s\Phi(z,y)-U(z)}s-B(z)
       \le -4|z|^2-|d|^2-\tfrac1{16}(x')^2+o(1).
\end{equation}

For a fixed constant $K_1$ specified below, set
\[
 \Xi(q_r)=q_r+K_1(r^2/s)q_r^2,\qquad
 v=\Xi(q_r)-U-sB+s|z|^2+\eta s .
\]
Here $0<\eta<R^2$. Since $q_r$ stays bounded and $r/s\to0$,
\[
 \Xi(q_r)-q_r=o(s),\qquad \Xi'(q_r)=1+o(1).
\]
By \eqref{margin}, $E=\{v>0\}\Subset B_R$ and $v(0)\ge\eta s$.
For the second assertion, use $y=r e_1$ at zero and $\rho(r e_1)=0$.
For every $z\in E$ and every maximizing $y$, we have
\begin{equation}\label{active}
 3|z|^2+|d(z,y)|^2\le\eta+o(1).
\end{equation}
In particular, the maximum is interior for small fixed $\eta$.

To verify \eqref{holes}, we show that $g_1(z)=z+r h(z)e_1$
maps $E$ off itself. For any maximizer $y$ at $z\in E$,
\[
 \frac{u(y)-u(z)}s\ge B(z)-|z|^2-\eta+\Phi(z,y)+o(1)
       \ge A(z)-C\sqrt{\eta}-o(1).
\]
We used $B-A\ge 2|z|^2$ and $\Phi\ge-C|d|$.
By \eqref{relative} and \eqref{active},
\[
 |u(y)-u(g_1(z))|/s\le C W_m(2r\sqrt{\eta})/W_m(r)
           \le C'\eta^{\nu/2}+o(1).
\]
Thus $u(g_1(z))-u(z)\ge(1-\epsilon)sA(z)$ on $E$ for any
fixed $\epsilon>0$ once $\eta$ is sufficiently small.
If $z,g_1(z)\in E$, then $A(g_1(z))/A(z)=1+o(1)$ by equicontinuity.
Adding the increments and applying \eqref{relative} to the combined
displacement gives
\[
 (2-o(1))(1-\epsilon)\le\frac{u(g_1^2(z))-u(z)}{s A(z)}
 \le 2^\nu e^{CR^2}+o(1),
\]
since $|g_1^2(z)-z|=(2+o(1))r|h(z)|$.
Choose $R$ and then $\epsilon$ with $2^\gamma e^{CR^2}<2(1-\epsilon)$,
possible since $\nu\le\gamma<1$. Decreasing $\eta$ accordingly
gives a contradiction. Hence $g_1(E)\cap E=\varnothing$.
On each slice, $g_1$ is injective with area Jacobian at least $1/2$
since $Dg_1=I+O_\psi(r)$. If a disk of radius $r$ contains
more than half its area in $E$, the image of this part lies
outside $E$ in the concentric disk of radius $3r$.
This proves \eqref{holes}.

For fixed $|d|\le1/4$, both $Y_d(z)=z+rh(z)e_1+rd$ and
$\Phi(z,Y_d(z))$ are uniformly Lipschitz. Hence \eqref{relative},
$|\Xi'|\le2$ and the uniform doubling bound for $W_m$ give, for
$t=|z-z'|\le r$,
\[
 |v(z)-v(z')|\le C_\psi\big(s W_m(t)/W_m(r)+(1+s)t\big)
 \le C'_\psi s(t/r)^{\sigma/2}.
\]
Indeed, the same bound holds for every branch of the maximum, and
$r/s\to0$. This proves \eqref{profile}.

\subsection{Admissibility and conclusion}\label{supports}
We write $v=Q-P$ with
\begin{align*}
 P&=(1+sc)U,\\
 Q&=\Xi(q_r)+s|z|^2+s(c-a)\Psi
       +sa\operatorname{Re}\zeta+sa\rho_1+C_s .
\end{align*}
Here $C_s=-s+scU(0)-s(c-a)\Psi(0)+\eta s$ and $c\ge a$.
We show that every $C^2$ upper test for $Q$ on $E$ has
$\widehat\omega$-admissible Hessian. Subtracting the smooth terms
and inverting $\Xi$ locally reduces such a test to an upper test
$q_0$ for $q_r$. Write $\mathcal H v[\xi]=\partial_\xi\partial_{\bar\xi}v$.

Fix $z\in E$ and choose a displacement attaining the local
maximum in $q_r(z)$, with endpoint $y$. We transfer the upper test
by a holomorphic affine map whose differential is an isometry. Put
\[
 A_1=e_1\otimes dh(z),\qquad
 V=g(y)^{-1/2}\exp\!\big(r(A_1-A_1^*)\big)g(z)^{1/2}.
\]
We use the matrix convention $|\xi|_g^2=\xi^*g\xi$.
The exponential is unitary, so $V^*g(y)V=g(z)$.
Set $Y(w)=y+V(w-z)$. By \eqref{active}, the constraint stays
strict locally, so $q_0(w)+s\Phi(w,Y(w))$ touches $U\circ Y$ from
above at $z$. Its Hessian $B_0$ thus lies in the closed $k$-cone
for $\omega(z)$ by the isometry. In the case of a change to the flat
metric, it lies in the closed $(k+1)$-cone for $\omega(z)$ and hence
in the closed $k$-cone for $\beta$ by the metric comparison.
The normal coordinates give $g(y)-g(z)=O(rR)$ when $r<R/4$.
Expanding the exponential gives
\begin{align*}
 V&=I+r(A_1-A_1^*)+O_\psi(rR+r^2),\\
 \partial_\xi[d(w,Y(w))]_{w=z}
   &=((V-I)/r-A_1)\xi
     =-A_1^*\xi+O_\psi(R)|\xi|.
\end{align*}
Here the commutator from conjugation by $g(z)^{1/2}$ costs
$O_\psi(rR^2)$. Since $A_1^*\xi=(dh(z))^*\xi_1$, we obtain
\[
 |\partial_\xi d|^2\le C_\psi\big(|\xi_1|^2+R^2|\xi|^2\big).
\]
The first term of $\Phi(w,Y(w))$ is pluriharmonic and the
second is $L$ times the squared norm of a holomorphic vector.
Consequently, $\mathcal H(\Phi(w,Y(w)))[\xi]=L|\partial_\xi d|^2$.
Subtracting $sL|\partial_\xi d|^2$ from $B_0[\xi]$ gives
\begin{equation}\label{rankone}
 \mathcal H q_0[\xi]\ge B_0[\xi]-C_1s\big(|\xi_1|^2+R^2|\xi|^2\big),
\end{equation}
where $C_1$ depends on $L$ and the net.

We use the gradient to absorb the error in the first direction.
With $y$ fixed, $q_0(w)$ also touches $U(y)-s\Phi(w,y)$
from above at $z$. Consequently,
\begin{align*}
 (r/s)\partial_\xi q_0
 &= -r\partial_{z,\xi}\Phi(z,y)\\
 &=\frac{\nu}{2h(z)}\xi_1+
       L\sum_i\bar d_i\xi_i+O_\psi(r)|\xi|.
\end{align*}
Indeed, $\partial_{z,\xi}d=-\xi/r-e_1dh(\xi)$ and
$\partial_{z,\xi}(d_1/h)=-\xi_1/(rh)-(h+d_1)dh(\xi)/h^2$.
Since $|h|\le2$, the first coefficient has modulus at least
$\nu/4$. By \eqref{active} and $|a+b|^2\ge|a|^2/2-|b|^2$, we get
\[
 (r/s)^2|\partial_\xi q_0|^2
 \ge c_\nu|\xi_1|^2-C_2(\eta+o(1))|\xi|^2,\qquad
 c_\nu=\nu^2/32 .
\]
For $\Xi(t)=t+K_1(r^2/s)t^2$, the chain rule reads
\[
 \mathcal H(\Xi(q_0))[\xi]
 =\Xi'(q_0)\mathcal Hq_0[\xi]+2K_1(r^2/s)|\partial_\xi q_0|^2 .
\]
The coefficient of the last square is chosen so that
$(r^2/s)(s/r)^2=s$. Using $0<\Xi'(q_0)\le2$ and
\eqref{rankone} now gives
\begin{align*}
 \mathcal H(\Xi(q_0)+s|w|^2)[\xi]
 &\ge \Xi'(q_0)B_0[\xi]
     +(2K_1 c_\nu-2C_1)s|\xi_1|^2\\
 &\quad +s\big(1-2C_1R^2-2K_1C_2(\eta+o(1))\big)|\xi|^2 .
\end{align*}
We take $K_1\sigma^2/32>C_1$ so that $K_1 c_\nu>C_1$
uniformly, decrease $R$ so that $2C_1R^2<1/4$,
and then take $2K_1 C_2\eta<1/8$. We impose all earlier smallness
conditions on $R,\eta$ at the same time. Finally, take $r$ small.
The right side dominates the first term plus $s|\xi|^2/2$.
Thus the original upper test for $Q$ is admissible since
$s(c-a)dd^c\Psi$ and $sa\,dd^c\rho_1$ are in the closed cone by
the choice of references and \eqref{split-potential}.

Use $P_i=(1+sc)U_i$ from Lemma~\ref{local-approx}, on a chart
large enough to contain $\overline B_R$. Take $l=k$ for
$\widehat\omega=\omega$ and $l=k+1$ when changing the metric.
The metric comparison gives admissibility and
\[
 (dd^cP_i)^k\wedge\widehat\omega^{n-k}
 \le C(1+sc)^k(dd^cU_i)^k\wedge\omega^{n-k}.
\]
To approximate $Q$, extend $\max(P,Q)$ by $P$ beyond $B_R$.
On $E$, this function equals $Q$. At every other point, an upper
test also touches the admissible function $P$, since $E\Subset B_R$.
The extension is therefore locally admissible. Apply
Lemma~\ref{local-approx} with $\eta=\widehat\omega$ on a slightly
larger ball to get the required approximants on compact subsets of $E$.

Thus \eqref{localmass} holds with $f_0=C'fJ_g$ where
$dV=J_g\,dV_{\rm Euc}$. Since $J_g\asymp1$, this preserves the
required weak or Lorentz bounds up to fixed factors by comparison
of distribution functions. Proposition~\ref{heights} now gives
$s\le C W(r)\le C W_m(r)$, contradicting $s/W_m(r)\to\infty$.
This proves both finite-exponent upper bounds.

\section{Radial estimates for the trace}\label{kernels}

We turn to bounded densities. A bound for the mass of
$\tr_\omega\chi_u$ on small balls gives a modulus of continuity
by the Newton potential formula. To estimate this mass, we replace
the indicator of the ball by a radial kernel. Its Laplacian has
a negative atom at the center and a positive density elsewhere.
This gives a way to compare the Hessian at the center with its
average on the ball.

We first differentiate the potential while varying the radius
with the center. Section~\ref{sec:matrix} treats the error caused
by this variation. Proposition~\ref{trace-test} then gives two
inequalities used to prove \eqref{square-mod}, \eqref{gradient}
and \eqref{boundpower}.

\subsection{The radial potential}
For now, let $u$ be smooth and $0<f\le K$. All estimates will be
independent of $\inf f$ unless a lower bound is specified.
At each point, write $T$ for the matrix of $\chi_u$ in a unitary
frame for $\omega$, and $S=\tr T$. Recall that $N=2n$. Since
$\Gamma_k\subseteq\Gamma_2$,
\begin{equation}\label{cone}
 S>0,\qquad |T|^2=S^2-2\sigma_2(T)\le S^2,\qquad
 \sigma_k(T)=\binom nk f .
\end{equation}
Here $|\cdot|$ is the Hilbert--Schmidt norm. Use the distance $d$
and volume $dV_g$ of the metric with line element $dz^*g\,dz$.
The positive measure $d\nu=S\,dV_g$ has fixed total mass by Stokes'
theorem. By \eqref{initial-holder} with $\widehat p=2n/k$, fix
$0<\gamma<1$ such that
\begin{equation}\label{basic}
 \|u\|_{C^{0,\gamma}}\le C,\qquad
 \nu(B_r(x))\le C r^{N-2+\gamma}.
\end{equation}
Indeed, test $\tr_\omega\chi+\tr_\omega dd^cu$ with a cutoff equal to
one on $B_r(x)$ and supported on $B_{2r}(x)$. Integrating by parts
against $u-u(x)$ gives $Cr^N+Cr^{N-2}\osc_{B_{2r}(x)}u$.

Fix $0<\beta_0<\min(\gamma,1/2)$. We allow $0\le\beta\le\beta_0$.
The choice $\beta=0$ gives the moduli of continuity. A small positive
$\beta$ will give the gradient estimate. For a radius $t>0$, put
\begin{equation}\label{kernel}
 m=(r^2+t^2)^{1/2},\qquad a=1+\beta,\qquad
 G_t(r)=r^{2-N}(r+m)^{-a}.
\end{equation}
In $\R^N$, with $\Delta$ the ordinary Laplacian, we have
\begin{equation}\label{delta-kernel}
 \Delta G_t=K_t-c_t\delta_0,\qquad
 c_t=(N-2)|\mathbb S^{N-1}|t^{-a}.
\end{equation}
To see the regular part, write $F=(r+m)^{-a}$. Then
$F'=-aF/m$ and $F''=F(a^2/m^2+ar/m^3)$, so
\[
 K_t= r^{2-N}\big(F''+(3-N)F'/r\big)
     = a G_t\left(\frac{N-3}{rm}+\frac a{m^2}+\frac r{m^3}\right).
\]
The singular part in \eqref{delta-kernel} follows from $\lim_{r\downarrow0}r^{N-2}G_t=t^{-a}$.
In particular, since $N\ge4$,
\begin{align}
 G_t&\asymp r^{2-N}m^{-a},&
 K_t&\asymp r^{1-N}m^{-a-1},&
 r^2K_t&\le C G_t,\label{sizes}\\
 -t\partial_t G_t&=\frac{at^2G_t}{m(r+m)}\le Ct^2K_t,&
 r|K_t'|&\le CK_t,& r^j|G_t^{(j)}|&\le C G_t\quad(1\le j\le3).
 \label{time}
\end{align}
All constants are uniform in $\beta$.

Fix a nonnegative smooth radial cutoff $\vartheta$, equal to one
near zero and supported strictly below the injectivity radius. Choose $R_0>0$ so small that $\vartheta=1$ on $[0,2R_0]$. For
$0<t\le R_0$, put
\begin{equation}\label{potential}
 P_t(x)=\int_X\vartheta(d(x,y))G_t(d(x,y))\,d\nu(y).
\end{equation}
By \eqref{basic} and \eqref{sizes},
\begin{equation}\label{sizeP}
 P_t(x)\le C t^{\gamma-a},\qquad
 \int_X d(x,y)\vartheta(d(x,y))G_t(d(x,y))\,d\nu(y)\le C .
\end{equation}
Indeed, a shell of radius $r$ contributes at most
$Cr^\gamma\max(r,t)^{-a}$ to the first integral. For the second
one, sum $Cr^{\gamma-\beta}$, using $\beta_0<\gamma$.
In particular, $P_t/c_t=O(t^\gamma)$.

\subsection{Changing the radius with the center}\label{sec:normal}
Fix a center $x$ and unitary holomorphic normal coordinates with
$x=0$. On a small ball $B_{R_1}$, the cutoff is one for distances from
zero and $g(\zeta)=I+O(|\zeta|^2)$. We use the convention
$\xi^*B\xi$ for Hermitian forms. Write $\mathcal H$ for the complex
Hessian matrix, with entries $(\mathcal H U)_{ij}=U_{j\bar i}$.
For a local potential $U=u+\rho$, $dd^c\rho=\chi$, put
\[
 B(\zeta)=\mathcal H U(\zeta),\qquad
 T(\zeta)=g(\zeta)^{-1/2}B(\zeta)g(\zeta)^{-1/2}.
\]
Thus $B$ is a closed form, whereas $T$ takes values in the fixed
cone $\Gamma_k$. For $r=|\zeta|$, we have $|B-T|\le Cr^2 S$ by
\eqref{cone}. With $P=P_t(0)$ and $d\zeta$ Euclidean volume,
\eqref{sizes} and \eqref{sizeP} imply
\begin{equation}\label{moments}
   \int_{B_{R_1}} r^2K_t S\,d\zeta\le C P,\qquad
   \int_{B_{R_1}} r^3K_t S\,d\zeta\le C .
\end{equation}

To vary the radius, take a complex linear functional $\ell$ and set
$\tau(z)=\operatorname{Re}\ell(z)$. Define
\[
        t_z=e^{\tau(z)}t,
        \qquad V_\zeta=I+\zeta\ell .
\]
Here $\zeta\ell$ sends $\xi$ to $\zeta\ell(\xi)$.

\begin{lemma}\label{scaling}
At $z=0$, we have
\begin{equation}\label{dilate}
 \begin{aligned}
 4\mathcal H_z\big(e^{a\tau(z)}P_{t_z}(z)\big)\big|_{z=0}
 &=\int_{B_{R_1}}K_t V_\zeta^*T(\zeta)V_\zeta\,d\zeta
   -c_t T(0)+E,\\
 |E|&\le C_*P+C_\ell .
 \end{aligned}
\end{equation}
The constant $C_*$ is independent of $\ell$, $t$ and $\beta$. The second constant
is uniform on bounded sets of linear functionals.
\end{lemma}

\begin{proof}
The homogeneity of the kernel gives
\begin{equation}\label{scal}
       e^{a\tau} G_{t_z}(d)=
                   e^{(2-N)\tau}G_t(e^{-\tau}d).
\end{equation}
Write $G=G_t$. We first make the calculation with Euclidean distance and
measure $(\tr B)\,d\zeta=(\Delta U)\,d\zeta/4$.
Multiply $U$ by a cutoff equal to one on a larger ball and
extend it by zero. Denote this extension by $U_0$.
In the integral with $\Delta U_0$, change variables
$y=z+e^{\ell(z)}\zeta$. The Jacobian is $e^{N\tau}$.
We obtain
\begin{align*}
 &\int_{\R^N}e^{(2-N)\tau}G(e^{-\tau}|z-y|)
                                       \Delta U_0(y)\,dy\\
 &\qquad=\int_{\R^N}G(|\zeta|)\Delta_\zeta\big(U_0(z+e^{\ell(z)}\zeta)\big)\,d\zeta\\
 &\qquad=\int_{\R^N}K_t(|\zeta|)U_0(z+e^{\ell(z)}\zeta)\,d\zeta-c_t U_0(z).
\end{align*}
The map $Y_\zeta(z)=z+e^{\ell(z)}\zeta$ is holomorphic and
$dY_\zeta(0)\xi=\xi+\zeta\ell(\xi)=V_\zeta\xi$. Thus
\[
 \mathcal H_z(U_0\circ Y_\zeta)(0)
 =V_\zeta^*(\mathcal H U_0)(\zeta)V_\zeta .
\]
Differentiating the last integral gives the main terms on the
right of \eqref{dilate} with $B$ in place of $T$. The coefficient
$4$ on the left comes from $\Delta U=4\tr B$.
Terms away from $B_{R_1}$ cost $C_\ell$. To see this with the
cutoff derivatives of $U_0$, insert a smooth cutoff in the
fixed annulus and integrate by parts against the smooth kernels.
The terms containing $B$ itself there are bounded by the
total trace mass. We can replace $B$ by $T$ on $B_{R_1}$, since
\[
 \int_{B_{R_1}} K_t(1+|\ell|r)^2|B-T|\,d\zeta
        \le C\int r^2 K_t S\,d\zeta+C_\ell\int r^3K_t S\,d\zeta
        \le C_*P+C_\ell .
\]

To estimate the metric errors, return to the kernels before
the change of variables. At $z=0$ and $r=|y|$, the difference
$d(z,y)^2-|z-y|^2$ has $z$ derivatives of orders $j=0,1,2$
bounded by $C r^{4-j}$. This follows by Taylor expansion at $(0,0)$,
since in Kähler normal coordinates \cite[Theorem~2.6]{JW} the metric
has no linear term and the smooth squared distance agrees with
$|z-y|^2$ through order three.
Taking the square root gives errors $O(r^{3-j})$ in distance.
Thus, at fixed $\tau=0$, the kernel difference in
\eqref{scal} and its $z$ derivatives of orders $j\le2$
are bounded by $C r^{2-j}G(r)$ by \eqref{time}.
When one or two derivatives act on $\tau$, the error for
the second derivative is bounded by $C_\ell rG(r)$.
More explicitly, for $D(z,y)=d(z,y)$ and $D_0(z,y)=|z-y|$
set $\mathcal G(\tau,s)=e^{(2-N)\tau}G(e^{-\tau}s)$.
For $i+j\le2$ at $(z,\tau)=(0,0)$, we have
\[
 \big|\partial_\tau^i\nabla_z^j
   [\mathcal G(\tau,D)-\mathcal G(\tau,D_0)]\big|
                          \le C r^{2-j}G(r).
\]
For example, in the second spatial derivative, the three errors
are bounded by
\[
 C\big(r^3\sup|G'''|+r^2\sup|G''|+r\sup|G'|\big)\le C G(r).
\]
We take the suprema on $[r/2,2r]$. Each derivative in $\tau$
introduces only a constant term and a radial derivative
multiplied by its radius.
The coordinate density of $d\nu$ differs from $\tr B$ by
$O(r^2 S)$. Its contribution is bounded by the same two
integrals of $G S$ and $rG S$.

To justify differentiation at the moving pole, exclude $|y-z|<b$
by a smooth cutoff in $|y-z|/b$ before differentiation.
The extra terms in the difference on $b<|y|<2b$ are bounded
by $C_\ell G(|y|)S(y)$ at $z=0$. Their integral tends to zero
for each smooth solution and fixed $t$. The cut integrals
converge with two derivatives for fixed data by using $y=z+\zeta$
before differentiating. In these variables, the derivatives of
$d(z,z+\zeta)$ in $z$ are $O(|\zeta|)$ through order two, by smoothness
of the squared distance and its quadratic vanishing.
Finally, \eqref{sizeP} bounds all the errors as stated.
\end{proof}

\subsection{A matrix estimate for the change of scale}\label{sec:matrix}
The map $V_\zeta$ in \eqref{dilate} need not be unitary.
For $k<n$, conjugation by $V_\zeta$ can take a matrix out of the
cone. We will compare $V_\zeta$ with a unitary map after integration.
The linear terms cancel by closedness. To control the quadratic terms,
we average the closed form $B$ over dilations.

Use the pairing $\langle A,T\rangle=\tr(AT)$ and let
\[
 \mathcal A_k=\{A=A^*:\ \tr A=1,\quad
       \langle A,C\rangle\ge0\ \text{for all }C\in\overline\Gamma_k\}.
\]
Every $A\in\mathcal A_k$ is positive semidefinite by testing on
rank-one matrices. Thus $\mathcal A_k$ is compact. By separation,
$C\in\overline\Gamma_k$ precisely when all these pairings are
nonnegative. In the rest of this section, unmarked integrals are
over $B_{R_1}$ with Euclidean volume.

\begin{lemma}\label{matrix}
Consider a sequence in the coordinates of Section~\ref{sec:normal}
with $P=P_t(0)\to\infty$. Suppose $A\in\mathcal A_k$ varies along
the sequence, $A\to A_\infty$, and
\begin{equation}\label{small-pairing}
 J_A:=\int K_t\langle A,T\rangle\le CP .
\end{equation}
Let $\Pi$ be the orthogonal projection onto the range of $A_\infty$.
If $\ell=\ell\Pi$ and $|\ell|\le C$, then
\[
       \liminf\frac1P\int K_t\langle A,V_\zeta^*T V_\zeta\rangle\ge0 .
\]
\end{lemma}

\begin{proof}
For $k=n$, this is immediate from $T\ge0$. In general, write
$D=\zeta\ell$, $Z=D-D^*$ and $U_\zeta=\exp Z$. The pairing with
$U_\zeta^*T U_\zeta$ is nonnegative. Taylor expansion gives
\begin{align}
 \langle A,V_\zeta^*T V_\zeta-U_\zeta^*T U_\zeta\rangle
 &=2\operatorname{Re}(\ell T A\zeta)+Q(\zeta,T)+O(r^3 S),\label{unitary-expansion}\\
 Q(\zeta,T)&=\left\langle A,D^*TD-Z^*TZ
       -\tfrac12\big((Z^*)^2T+TZ^2\big)\right\rangle .\notag
\end{align}
The error integrates to $O(1)$ by \eqref{moments}. The same holds
for the cost of replacing $T$ by $B$ in the two displayed terms.

For the linear term, diagonalize $A$ by a unitary change of coordinates.
Closedness and radial integration by parts give, for each $i,j$,
\begin{equation}\label{radial}
   \int K_t\zeta_j B_{ij}=\int K_t\zeta_i B_{jj}.
\end{equation}
Indeed, write $K_t\zeta_j=\partial_{\bar j}F_1(|\zeta|^2)$ with
$F_1(R_1^2)=0$, and use
$\partial_{\bar j}B_{ij}=\partial_{\bar i}B_{jj}$ between two
integrations by parts. One may first truncate the radial kernel,
since $rK_t$ is locally integrable for fixed $t$. Multiplying \eqref{radial} by $A_{jj}$ and summing over $j$ gives
\[
 \int K_t B A\zeta=\int K_t\zeta\,\langle A,B\rangle .
\]
Replacing $B$ by $T$ on the right costs $O(1)$. For any fixed
$\delta>0$, the integral of $rK_t\langle A,T\rangle$ is bounded by
$\delta J_A+O_\delta(1)$, by the total trace mass away from zero.
Dividing by $P$, using \eqref{small-pairing} and then letting
$\delta\downarrow0$ shows that the linear term contributes $o(P)$.

It remains to show that $\int K_t Q(\zeta,B)=o(P)$. By
\eqref{moments}, the direct bound is only $O(P)$. To see why the
leading term vanishes, we average the rescaled matrices so that
the quadratic integral becomes an integral on a fixed annulus.
Index the sequence by $j$, writing $K_j$ for the corresponding kernel.
Set $\rho_j=P_j^{-1/(2N)}$ and, on $|y|<R_1/\rho_j$, define
\begin{equation}\label{rescaling}
 \mathcal B_j(y)=\frac1{P_j}\int_0^{\rho_j}
             s^{N+2}K_j(s)B_j(sy)\,\frac{ds}{s}.
\end{equation}
Define $\mathcal T_j,\mathcal S_j$ by the same formula with $T_j,S_j$.
Each $\mathcal B_j$ is closed, since $s^2B_j(sy)$ is the pullback
of the closed form by $y\mapsto sy$. For fixed $L\ge1$ and large $j$, changing
variables $\zeta=sy$ and interchanging integrals gives
\begin{align*}
 \int_{|y|<L}\mathcal S_j(y)\,dy
 &=\frac1{P_j}\int_{r<L\rho_j} S_j(\zeta)
                 \int_{r/L}^{\rho_j}sK_j(s)\,ds\,d\zeta\\
 &\le \frac{C L^{N-1+\beta_0}}{P_j}\int r^2 K_j(r) S_j(\zeta)\,d\zeta
 \le C L^{N-1+\beta_0}.
\end{align*}
Indeed, $\int_b^\infty sK_j(s)\,ds\le C b^2K_j(b)$ since $N\ge4$,
and $K_j(r/L)\le C L^{N+1+\beta_0}K_j(r)$ by \eqref{sizes}.
The same computation with $\langle A_j,T_j\rangle$ in place of $S_j$
bounds the integrated pairing on $B_L$ by
$C_L\rho_j^2 J_{A_j}/P_j=o(1)$.
Also $|\mathcal B_j-\mathcal T_j|\le C_L\rho_j^2\mathcal S_j$ there.

Since $|\mathcal T_j|\le\mathcal S_j$ by \eqref{cone}, we can pass
to a subsequence on which $\mathcal B_j$ and $\mathcal T_j$ have
the same local weak limit, a closed matrix-valued measure
$\mathcal T$ on $\C^n$ with
\[
 |\mathcal T|\le\tr\mathcal T,\qquad
 (\tr\mathcal T)(B_L)\le C L^{N-1+\beta_0},\qquad
 \langle A_\infty,\mathcal T\rangle=0 .
\]
We claim that $\Pi\mathcal T=\mathcal T\Pi=0$.
Convolve with a nonnegative smooth mollifier of compact support and
denote the resulting matrix by $M$. In coordinates with
$A_\infty=\diag(a_1,\ldots,a_m,0,\ldots,0)$, $a_i>0$, closedness gives
\[
 \sum_{i=1}^m a_i\partial_i\partial_{\bar i}M_{pq}
 =\partial_q\partial_{\bar p}\langle A_\infty,M\rangle=0 .
\]
After rescaling the first $m$ variables, Liouville's theorem
\cite[Section~2.2]{Ev} makes the nonnegative harmonic trace, hence
also every entry bounded by it, constant in those variables.
For $p\le m$, closedness gives
$\partial_{\bar l}M_{pq}=\partial_{\bar p}M_{lq}=0$ for all $l$.
The mean-value inequality forces these entire entries to vanish,
since their mean absolute values are $O(L^{-1+\beta_0})$.
Hermitian symmetry and removal of the mollifier prove the claim.

Pass to a further subsequence with $\ell_j\to\ell_\infty$ and let
$Q_\infty$ denote the resulting quadratic expression in
\eqref{unitary-expansion}. For $D=y\ell_\infty$, we have
$D\mathcal T=\mathcal T D^*=0$ because $\ell_\infty=\ell_\infty\Pi$.
Thus $D^*\mathcal T D=Z^*\mathcal T Z$, and the terms containing
$Z^2$ vanish in the pairing since $A_\infty\mathcal T=\mathcal T A_\infty=0$.
It follows that $Q_\infty(y,\mathcal T)=0$ as a measure.

Finally, we recover the original quadratic integral from
\eqref{rescaling}. For $0<\delta<1/2$, take a nonnegative smooth
$\eta$ supported in $(1,1+\delta)$ with $\int\eta(v)\,dv/v=1$.
By weak convergence,
\[
 \int \eta(|y|)Q_j(y,\mathcal B_j(y))\,dy\longrightarrow0 ,
\]
where this integral is over the support of $\eta$. Substituting
\eqref{rescaling} and using homogeneity of degree two in $y$ gives
\[
 \frac1{P_j}\int Q_j(\zeta,B_j(\zeta))
  \left(\int_{\substack{1<v<1+\delta\\r/v<\rho_j}}
       \eta(v)K_j(r/v)\,\frac{dv}{v}\right)d\zeta .
\]
For $r<\rho_j$, the expression in parentheses is
$(1+O(\delta))K_j(r)$ by \eqref{time}. The error is $O(\delta)$
after integration by \eqref{moments}. The part of either integral
with $r\ge\rho_j$ is $O(\rho_j^{-N}/P_j)=o(1)$, since
$r^2K_j(r)\le C r^{-N}$ on the ball and the total trace mass is fixed.
Letting $\delta\downarrow0$ proves the claim for the quadratic term.
The argument applies to every subsequence. Together with
\eqref{unitary-expansion} this proves the lemma.
\end{proof}

\subsection{An estimate at the maximizing center and radius}
We use the weight from \eqref{weight} with its parameter now denoted
by $b$. Thus $v=u-\psi$, $F(v)=1+bv-v^2/2$ and $H=e^{b\psi}F(v)$.
In particular,
\begin{equation}\label{H}
 \tfrac12\le F\le1,\qquad H_u>0,\qquad H_\psi\le0,\qquad
 H_u+H_\psi=bH.
\end{equation}
With $\delta_\chi$ from \eqref{cone-margin} and $C_*$ from
Lemma~\ref{scaling}, choose $4b\delta_\chi>C_*+4$ before fixing
the finite family of references $\psi$. All constants depending on
this family are now fixed.

\begin{proposition}\label{trace-test}
Let $\Lambda(t)>0$ be $C^1$ and let $(x,t)$ be an interior maximum of
\begin{equation}\label{max}
             \frac{P_t(x)}{H(x)\Lambda(t)},\qquad
             x\in X,\quad 0<t\le R_0 .
\end{equation}
Suppose at this scale, with $a=1+\beta$ as in \eqref{kernel},
\begin{equation}\label{tangent}
 \kappa=-\frac{t\Lambda'(t)}{\Lambda(t)}>0,\qquad
 a-\kappa\ge c_0>0,\qquad
 \Lambda(te^v)\le\Lambda(t)e^{-\kappa v}\quad\text{for small }|v|.
\end{equation}
Use normal coordinates at $x$, and put $P=P_t(x)$, $S_0=S(0)$,
$T_0=T(0)$. If $P$ is sufficiently large, then
\begin{align}
 \kappa P&\le Ct^2(c_t S_0+P),\label{scale-bound}\\
 P+J_A&\le C c_t\langle A,T_0\rangle\qquad(A\in\mathcal A_k).
 \label{pair-bound}
\end{align}
The constants and the threshold are uniform in $\beta,\Lambda,\kappa$
for fixed $c_0$.
\end{proposition}

\begin{proof}
First, hold $t$ fixed. The first derivative terms in
$e^{-b\psi}\mathcal H H$ on a vector $\xi$ are
\[
 -|v_\xi|^2+2bF'\operatorname{Re}(v_\xi\overline{\psi_\xi})
      +b^2F|\psi_\xi|^2
 \le b^2((F')^2+F)|\psi_\xi|^2 .
\]
Here $v_\xi=\partial v(\xi)$. Thus $\mathcal H H\le H_u\mathcal H u+C_b I$.
At the maximum, $\mathcal H P_t\le(P/H)\mathcal H H$. Apply
\eqref{dilate} with $\ell=0$ to obtain
\begin{equation}\label{raw}
 (c_t+4P H_u/H)T_0\ge\int K_t T-C_b P I.
\end{equation}
Recall from \eqref{sizeP} that large $P$ forces small $t$ and
$P/c_t\le Ct^\gamma$. Taking traces in \eqref{raw} therefore
bounds $\int K_t S$ by $C_b(c_tS_0+P)$. Differentiation in the
scale at the maximum and \eqref{time} give
\[
 \kappa P=-t\partial_tP_t(x)\le Ct^2\left(\int K_t S+1\right).
\]
Here the two kernels with arguments $d(0,\zeta)$ and $|\zeta|$
are comparable, and the part away from $B_{R_1}$ uses only the fixed
mass of $\nu$. This proves \eqref{scale-bound}.

Pairing \eqref{raw} with $A$ yields
$J_A\le 2c_t\langle A,T_0\rangle+C_bP$ for large $P$.
It therefore suffices to prove $P\le c_t\langle A,T_0\rangle$. Otherwise, take a sequence with $P\to\infty$ and
$c_t\langle A,T_0\rangle<P$. Then \eqref{raw} gives $J_A=O(P)$.
Pass to a subsequence with $A\to A_\infty$ and take $\Pi$ as in
Lemma~\ref{matrix}. Set
\[
 \ell=-\frac{2b}{a-\kappa}\,\partial\psi(0)\Pi,\qquad
 \tau=\operatorname{Re}\ell,\qquad Q=(a-\kappa)\tau+b\psi .
\]
Since $a-\kappa\ge c_0$, the functional $\ell$ is uniformly bounded.
Also $\partial\tau=\ell/2$, so
$\partial Q(0)=b\partial\psi(0)(I-\Pi)$. Hence
$\partial Q(0)A\partial Q(0)^*=o(1)$. This is why it suffices to
change scale along the range of $A_\infty$.

By maximality and \eqref{tangent}, for $t_z=te^{\tau(z)}$, we have
\[
 e^{a\tau(z)}P_{t_z}(z)
       \le \frac{P}{H(0)}e^{Q(z)}F(v(z)),
\]
with equality at zero. After the factor $e^Q$ is removed, the first
derivative terms of the Hessian on the right are bounded above by
$((F')^2+F)|Q_\xi|^2$, by the same completion of the square as above.
Their contribution after pairing with $A$ is $o(P)$.
Since $\tau$ is pluriharmonic, the remaining second derivatives give
\[
 P\left(b\mathcal H\psi+\frac{F'}F\mathcal H v\right)
 =\frac{P}{H}\big(H_u T_0+H_\psi\chi_\psi(0)\big)-bP\chi(0).
\]
Use \eqref{dilate} and pair with $A$. By \eqref{H},
$H_\psi\langle A,\chi_\psi(0)\rangle\le0$, and
$\langle A,\chi(0)\rangle\ge\delta_\chi$ by \eqref{cone-margin}.
It follows that
\begin{align*}
 \int K_t\langle A,V_\zeta^*TV_\zeta\rangle
 &\le(c_t+4P H_u/H)\langle A,T_0\rangle
           -(4b\delta_\chi-C_*-o(1))P+C_\ell\\
 &\le -P .
\end{align*}
The last inequality uses $P/c_t\to0$ and the choice of $b$.
This contradicts Lemma~\ref{matrix} and proves \eqref{pair-bound}.
\end{proof}

\section{Bounded densities and Hölder gradients}\label{trace-results}

We prove \eqref{square-mod}, \eqref{gradient} and \eqref{boundpower}
for smooth $u$ with $0<f\le K$, and pass to the limit at the end
of the section.
Recall that $P_t$ in \eqref{potential} is the potential of
$d\nu=(\tr_\omega\chi_u)\,dV_g$. At a maximum of
$P_t/(H\Lambda)$, Proposition~\ref{trace-test} relates $P_t$ to
the density at the center. For $k=2$, we will also use information
about the density on the surrounding annuli.

\subsection{Consequences of the equation}
At such a maximum $(x,t)$, let $P=P_t(x)$, $T_0=\chi_u(x)$ in a
unitary frame and $S_0=\tr T_0$. Suppose $P$ is above the threshold
in Proposition~\ref{trace-test} and $Ct^2\le\kappa/2$, where
$\kappa=-t\Lambda'/\Lambda$ and $C$ is from \eqref{scale-bound}.
Put $d_0=P/c_t$ with $c_t$ as in \eqref{delta-kernel}.
Absorbing $Ct^2P$ on the left of \eqref{scale-bound} gives
\begin{equation}\label{scale-lower}
                   S_0\ge c\kappa d_0/t^2 .
\end{equation}
Since \eqref{pair-bound} holds for every $A\in\mathcal A_k$, separation
gives $B_0=T_0-c d_0 I\in\overline\Gamma_k$ for some fixed $c>0$.
All the terms in the expansion of $\sigma_k(B_0+c d_0 I)$ are
nonnegative since $\sigma_j(B_0)\ge0$ for $j\le k$. Keeping only
the terms of degree zero and one in $B_0$ gives
\[
 \binom nk f(x)\ge \binom nk (c d_0)^k+
   \binom{n-1}{k-1}(c d_0)^{k-1}\tr B_0
 \ge c' d_0^{k-1} S_0 .
\]
As $c_t\asymp t^{-1-\beta}$, \eqref{scale-lower} gives
\begin{equation}\label{power-test}
             \kappa P^k\le C f(x)t^{2-k(1+\beta)} .
\end{equation}

For $k=2$, we also need the density on an annulus. Set
$h=\sqrt f$ and take $A=(I-T_0/S_0)/(n-1)$. By \eqref{cone},
this belongs to $\mathcal A_2$. More precisely,
\[
 \langle A,T_0\rangle=\frac{nf(x)}{S_0},\qquad
 \langle A,T\rangle\ge\frac{S-|T|}{n-1}
                  =\frac{nf}{S+|T|}\ge\frac{nf}{2S}.
\]
Here $T=T(\zeta)$ is taken in the unitary frame of
Section~\ref{sec:normal} and $S=\tr T$. On $r=|\zeta|\ge t$, we have $\sqrt{G_t K_t}\ge c r^{-N-\beta}$.
For $t<\rho$ in the normal coordinate ball, Cauchy--Schwarz gives
\begin{equation}\label{annulus}
 \int_{t<|\zeta|<\rho}\frac{h(\zeta)}{|\zeta|^{N+\beta}}\,d\zeta
 \le C\left(\int G_t S\right)^{1/2}J_A^{1/2}
 \le C\sqrt{P J_A}
 \le \frac{C h(x)t^{-\beta}}{\sqrt\kappa}.
\end{equation}
The last bound follows from \eqref{pair-bound} and
\eqref{scale-lower}. It is important that the factor $h(x)$ has
been retained.

In each application, we bound \eqref{max} by contradiction.
For fixed smooth data, $P_t$ stays bounded as $t\downarrow0$ since
$G_t\le C r^{1-N-\beta}$ and $\beta<1$. The weights used below are
bounded below and diverge at zero. Thus the maximum is attained.
Along a sequence of unbounded maxima, $P\to\infty$ and $t\to0$
by \eqref{sizeP}. In particular, the maximum is interior. For a fixed
positive $\kappa$, the condition $Ct^2\le\kappa/2$ holds eventually.

\subsection{The power estimate for \texorpdfstring{$k\ge3$}{k at least three}}
Put $\alpha=2/k$, take $\beta=0$ and choose
$\Lambda(t)=t^{\alpha-1}$. Then \eqref{tangent} holds with
$\kappa=1-\alpha>0$. By \eqref{power-test},
$P^k\le C K t^{2-k}$ at any sufficiently large maximum with $t$
small. This bounds \eqref{max}, since $H$ is bounded away from zero.
For every center, we conclude that
\begin{equation}\label{mass-k}
      c t^{1-N}\nu(B_t(x))\le P_t(x)\le Ct^{\alpha-1},
      \qquad \nu(B_t(x))\le Ct^{N-2+\alpha}.
\end{equation}
The first inequality follows from the lower bound for $G_t$ on
$B_t(x)$. The passage to \eqref{boundpower} is given in
Section~\ref{potential-conclusion} below.

\subsection{The gradient estimate for \texorpdfstring{$k=2$}{k = 2}}
Suppose $\lambda\le f\le K$ with $\lambda>0$.
Take a small fixed $0<\beta\le\beta_0$ and
$\Lambda(t)=t^{-\beta/2}$, so $\kappa=\beta/2$.
For a fixed small $\rho$ and $t\to0$, \eqref{annulus} implies
\[
  \sqrt\lambda\,\frac{t^{-\beta}-\rho^{-\beta}}{\beta}
     \le C\sqrt K\,\frac{t^{-\beta}}{\sqrt\beta}.
\]
The constant is independent of $\beta$. Multiplying by $\beta t^\beta$
and letting $t\to0$ would give $\sqrt\lambda\le C\sqrt{K\beta}$,
which is impossible if $\beta$ was chosen sufficiently small.
The maximum is therefore bounded. Using the kernel on $B_t(x)$ gives
\begin{equation}\label{mass-2}
 c t^{1-N-\beta}\nu(B_t(x))\le P_t(x)\le Ct^{-\beta/2},
 \qquad \nu(B_t(x))\le Ct^{N-1+\theta},\quad \theta=\beta/2 .
\end{equation}

\subsection{The modulus for \texorpdfstring{$k=2$}{k = 2} when the density can vanish}
We take $\beta=0$ throughout this subsection. To see the origin
of the square root of the logarithm, first take
$\Lambda(t)=\sqrt{1+\log(R_0/t)}$. Then
$\kappa=1/(2\Lambda(t)^2)$ and \eqref{tangent} holds by concavity of
$\log\Lambda(te^v)$ in $v$. Since $t^2=o(\kappa)$, \eqref{power-test}
immediately gives $P\le C\sqrt K\,\Lambda(t)$. We now refine this
choice to obtain the first inequality in \eqref{square-mod}.

Recall that $\mu(s)$ is the oscillation of $h=\sqrt f$ at distances
less than $s$ and $R$ is the fixed radius in Theorem~\ref{bounded}.
Our aim is to prove
\begin{equation}\label{square-potential}
 P_t(x)^2\le C\left(1+\int_t^R\mu(s)^2\,\frac{ds}{s}\right).
\end{equation}
At a large maximum, \eqref{power-test} bounds $P^2$ by
$Ch(x)^2/\kappa$. To replace $h(x)$ by an oscillation, we use
\eqref{annulus}. If $h$ stays above $h(x)/2$ on an annulus, its
logarithmic width is at most $C/\sqrt\kappa$. We choose the weight
so that $\kappa$ changes by at most a fixed factor across an interval
of this length.

Use the logarithmic radius $s=\log(R_0/t)$. Choose $C_0$ so that
$d(0,\zeta)<C_0\rho$ for $|\zeta|<\rho$ in the chart, and decrease
$R_0$ so that $C_0R_0\le R$. For $0<\epsilon<1$, let $m(s)$ be
a continuous nonincreasing majorant of
$\epsilon+\mu(C_0R_0e^{-s})^2$ such that $m(0)=K+2$ and
\begin{equation}\label{majorant}
 D(s):=K+2+\int_0^s m(v)\,dv
 \le C+\epsilon s+\int_t^R\mu(v)^2\,\frac{dv}{v}.
\end{equation}
For instance, extend the function to be majorized by $K+2$ on the
negative half-line and average over $[s-1,s]$. This changes the
integral by at most $K+2$.

The natural weight $\sqrt{D(s)}$ has logarithmic derivative
$1/(2w_0(s)^2)$ with $w_0=\sqrt{D/m}$. To limit how fast $w_0$
can increase, take a small constant $\delta>0$ and set
\begin{equation}\label{slow-weight}
 w(s)=\min_{0\le v\le s}\{w_0(v)+\delta(s-v)\},\qquad
 \Lambda(t)=\sqrt{D(0)}
             \exp\left(\frac12\int_0^s\frac{dv}{w(v)^2}\right).
\end{equation}
Since $w_0$ is nondecreasing and $w_0(0)=1$, \eqref{slow-weight}
gives a nondecreasing function $w$ with
$1\le w\le w_0$, and $0\le w'\le\delta$ almost everywhere.
Where $w<w_0$ the running minimum of $w_0(v)-\delta v$ is locally
constant, so $w'=\delta$ there. Hence
\[
 0\le\log\frac{\Lambda(t)^2}{D(s)}
   =\int_0^s\left(\frac1{w^2}-\frac1{w_0^2}\right)dv
   \le\int_0^s\frac{w'}{\delta w^2}\,dv\le\frac1\delta.
\]
Thus $\Lambda^2$ is comparable to $D$, uniformly in $\epsilon$,
and tends to infinity for fixed $\epsilon$. The monotonicity of $w$
makes $\log\Lambda(te^v)$ concave in $v$. In \eqref{tangent}, we have
$\kappa=1/(2w(s)^2)\le1/2$, and $t^2=o(\kappa)$ uniformly since
$w(s)\le1+\delta s$.

Suppose the maxima in \eqref{max} are unbounded, allowing $\epsilon$
to vary. At a maximizing center $x$, \eqref{power-test} and
\eqref{annulus} now give
\[
 P\le C h(x)w(s),\qquad
 \int_{t<|\zeta|<\rho}\frac{h(\zeta)}{|\zeta|^N}\,d\zeta
       \le C h(x)w(s).
\]
These constants are independent of $\delta$. Fix $A$ large compared
with the second constant, then choose $\delta<1/(2A)$. Put
\[
       v=s-Aw(s),\qquad \rho=R_0 e^{-v}.
\]
As $s\to\infty$, $v\to\infty$ and $w(v)\ge w(s)/2$.
If $h(x)>2\mu(C_0\rho)$, the last integral is at least
$c h(x)\log(\rho/t)=c A h(x)w(s)$, a contradiction. Consequently,
\[
 h(x)^2\le4\mu(C_0\rho)^2\le4m(v)
       =4D(v)/w_0(v)^2\le 16D(s)/w(s)^2.
\]
It follows that $P^2\le C D(s)\le C\Lambda(t)^2$, contradicting
the unbounded maxima. The bound on \eqref{max} now holds for all
centers and scales. Use \eqref{majorant} and let $\epsilon\downarrow0$
at fixed $t$ to obtain \eqref{square-potential}.

\subsection{From the trace to the solution}\label{potential-conclusion}
We now deduce the three estimates for smooth densities.
In the coordinates of Section~\ref{sec:normal}, $\Delta U=4\tr B$
for $U=u+\rho$, and $(\Delta U)\,d\zeta$ is positive and comparable
to $\nu$ on a sufficiently small ball. Restrict it to an intermediate
ball and denote the resulting measure by $\sigma$. Set
\[
  \Gamma(y)=\frac{|y|^{2-N}}{(N-2)|\mathbb S^{N-1}|},\qquad
  W=\Gamma*\sigma .
\]
The bound \eqref{basic} gives $\|W\|_\infty\le C$ by summing over
dyadic shells. Since $-\Delta\Gamma=\delta_0$, the function $U+W$
is harmonic on the intermediate ball and has bounded first and second
derivatives on a smaller ball \cite[Section 2.2]{Ev}.

Put $\alpha=2/k$ in \eqref{mass-k} and $\alpha=1+\theta$ in
\eqref{mass-2}. In either case, $\sigma(B_l)\le C l^{N-2+\alpha}$,
so the Gaussian kernel gives
\[
 \|\partial_t e^{t\Delta}W\|_\infty
 =\|e^{t\Delta}\sigma\|_\infty\le C t^{\alpha/2-1}\qquad(t>0).
\]
Since $0<\alpha<2$ and $\alpha\ne1$, the heat characterization
\cite[Theorem~11]{St} gives \eqref{boundpower} and \eqref{gradient},
respectively.

For \eqref{square-potential}, use $\beta=0$ and $t=C_1r$ with
$C_1$ a sufficiently large geometric constant. Near either point,
$G_t(l)\ge c l^{2-N}/t$ for $l\le t$. Farther away,
$G_t(l)\asymp l^{1-N}$ controls the derivative of the Newton kernel.
Splitting into the two near balls and their complement thus yields
\[
 |u(x)-u(y)|\le Cr\big(1+P_{C_1r}(x)+P_{C_1r}(y)\big).
\]
This gives \eqref{square-mod} on small balls. The uniform bound on
$u$ covers the remaining distances.

\subsection{Passage to measurable densities}
To preserve the modulus in \eqref{square-mod}, smooth $f^{1/k}$
in slightly larger charts by nonnegative convolution kernels and
combine the averages with a smooth nonnegative partition of unity.
If $h_j$ is the result, put
\[
 f_j=\frac{V_k(h_j+1/j)^k}{\int_X(h_j+1/j)^k\,dV}.
\]
Then $f_j\to f$ in every finite $L^p$, $0<f_j\le2K$ for large $j$,
and $f_j\ge\lambda/2$ if $f\ge\lambda>0$. When $k=2$ let $\mu_j$
be the oscillation of $\sqrt{f_j}$. At Lebesgue points separated
by less than $t$, the values of $\sqrt f$ differ by at most $\mu(t)$,
as follows by taking small neighborhoods of the two points. Comparing
the averages at the same translation vector, and allowing for the
change of partition weights, gives for a fixed $A\ge1$
\[
 \mu_j(t)\le C\mu(At)+Ct,\qquad
 \int_r^R\mu_j(t)^2\,\frac{dt}{t}
 \le C+C\int_r^R\mu(t)^2\,\frac{dt}{t}.
\]
The first inequality holds for small $t$. For the second inequality, use
boundedness at larger distances and change variables $v=At$.
Section~\ref{initial} gives uniform convergence of the solutions.
Under the lower bound, a subsequence converges in $C^1$, and the
gradient Hölder estimate passes to the limit. This proves
\eqref{square-mod}, \eqref{gradient} and \eqref{boundpower}.
We prove Theorem~\ref{bounded}(1.b) in Section~\ref{kahler-class}.

\section{The Lipschitz estimate in a Kähler class}\label{kahler-class}

In Theorem~\ref{bounded}(1.b), fix a Kähler form $\eta=\chi+dd^c\rho$
with matrix $g$. Normalize $w=u-\rho$ by $\min_X w=0$. Then
$\eta_w=\chi_u\ge0$ and $w$ solves \eqref{equation} for $k=2$
with background $\eta$ and reference metric $\omega$.

\subsection{Smooth obstacles and a matrix estimate}
By Sections~\ref{initial} and~\ref{trace-results}, smooth normalized
solutions $\psi_j$ with $0<f_j\le2K$ converge uniformly to $w$.
Writing $\sigma_{2,g}(T)=\sigma_2(g^{-1}T)$, each $\psi=\psi_j$ satisfies
\begin{equation}\label{class-obstacle}
 0\le\psi\le M,\qquad
 \sigma_{2,g}(\eta_\psi)\le K_2\quad\text{wherever }\eta_\psi\ge0 .
\end{equation}
Indeed, use \eqref{initial-holder} and, where $\eta_\psi\ge0$,
$\eta_\psi^2\wedge\eta^{n-2}\le C\eta_\psi^2\wedge\omega^{n-2}$.
No sign is required elsewhere. With $\eta$ fixed, $C,M,K_2$ depend
only on $X,\omega,\chi,K$. Subscripts indicate further dependence.

For $0\le a\le3/4$, we add a small constant to Berman's exponential
penalty \cite[Section~2.1]{Ber} and solve
\begin{equation}\label{class-pen}
 W=(1-a)g+dd^cv>0,\qquad D=\det_g W=\delta+e^{\lambda(v-\psi)},
 \qquad 0<2\delta<4^{-n}.
\end{equation}
For $\lambda>0$, apply \cite[Theorem~3.1(1)]{CXvis} to $\det_g^{1/n}$
with $G(x,t)=n^{-1}\log(\delta+e^{\lambda(t-\psi(x))})$.
Since $G_t>0$, the linearization $L-b$ with $L=\tr_W dd^c$ and
$b=\lambda(D-\delta)/D$ is invertible, giving smooth dependence on $a$.
Put
\[
 \begin{gathered}
 S=\tr_g W,\quad h=\tr_W g,\quad H=(1-a)g+dd^c\psi,\quad
 p=-v_a,\quad Q=1-v_{aa},\\
 B=g+dd^cp,\qquad P=\partial p,\qquad
 \mathcal M=W+PP^*/Q .
 \end{gathered}
\]
We use columns for gradients and $|E|_W^2=\tr(W^{-1}EW^{-1}E^*)$ for matrices.

\begin{lemma}\label{class-matrix}
For $0\le a\le1/2$, small $\delta$ and large $\lambda$, we have
$0\le p\le C$, $Q\ge1$ and
\[
 \mathcal M\le C_\psi g,\qquad \mathcal M\le H+C_\psi p\,g,\qquad
 \limsup_{\lambda\to\infty}\sup_{a,x}a\,\tr_g\mathcal M\le C .
\]
Here $\delta$ is fixed in the limit.
\end{lemma}

\begin{proof}
At extrema of $v$, comparison with $(1-a)^n$ gives
$-C/\lambda\le v\le M+C/\lambda$. At a maximum of $v-\psi$,
$0<W\le H\le\eta_\psi$, so \eqref{class-obstacle} and Maclaurin's
inequality give $D\le (K_2/\binom n2)^{n/2}$ there and hence everywhere.
Differentiating $\log D$ in $a$ gives
\begin{equation}\label{class-linear}
 (L-b)p=-h,\qquad (L-b)(Q-1)=-|B|_W^2-b(\lambda-b)p^2 .
\end{equation}
The maximum principle gives $p\ge0$ and $Q\ge1$. By concavity,
$p(a)\le4(v(a)-v(a+1/4))\le C$ for $a\le1/2$.

In $g$-normal coordinates, extend a unit vector $\xi$ constantly and put
\[
 T=W_{\xi\bar\xi}+2\operatorname{Re}(\bar\zeta p_\xi)-Q|\zeta|^2,
 \qquad m=\mathcal M_{\xi\bar\xi}=\max_{\zeta\in\C}T .
\]
Apply $(\partial_\xi-\zeta\partial_a)(\partial_{\bar\xi}-\bar\zeta\partial_a)$
to $\log\det W=\log\det g+\log D$ with $\zeta$ fixed.
By closedness of $W$ and convexity of the logarithmic penalty,
\begin{equation}\label{class-variation}
 LT\ge b(T-H_{\xi\bar\xi}+|\zeta|^2)+|E|_W^2-C,\qquad
 E=\partial_\xi W+\zeta B .
\end{equation}
At $\zeta=p_\xi/Q$, still held fixed in $Y=\partial(p_\xi-\zeta Q)$,
the identity $m-T=|p_\xi-\zeta Q|^2/Q$ gives
\[
 Lm\ge LT+|Y|_W^2/Q,\qquad
 \partial_i m=E_{i\bar\xi}+\bar\zeta Y_i-\zeta g_{i\bar\xi}.
\]
By Cauchy--Schwarz,
$|E_{\cdot\bar\xi}+\bar\zeta Y|_W^2\le m(|E|_W^2+|Y|_W^2/Q)$,
since $m=W_{\xi\bar\xi}+Q|\zeta|^2$. Using
$|\zeta|^2\le m$ and $|g_{\cdot\bar\xi}|_W^2\le h$, we obtain
\[
 L\log m\ge b(1-H_{\xi\bar\xi}/m)-C/m
                        -2|\partial\log m|_W\sqrt{h/m}.
\]

For fixed $a$, maximize $\log(m/|\xi|_g^2)+\phi(v)$ over points
and directions, with $\phi(v)=-Av+v^2/2$. At the maximum,
$\partial\log m=-\phi'\partial v$ and $|L\log|\xi|_g^2|\le Ch$.
Completing the square in $|\partial v|_W$ gives
\[
 0\ge b(1-H_{\xi\bar\xi}/m)-C/m-Ch+
       \phi'(n-(1-a)h)-|\phi'|^2h/m .
\]
For $A$ large and $m$ above a uniform threshold, this yields
$b(1-H_{\xi\bar\xi}/m)+h\le C_0$. If $h\le2C_0$, then
$D\ge(n/h)^n>2\delta$, so $b\ge\lambda/2$. Otherwise,
$m<H_{\xi\bar\xi}$ and $b\ge c_\psi h$. Thus in both cases
$m\le2H_{\xi\bar\xi}$ for large $\lambda$, and
$\lambda(D-\delta)=bD\ge c_{\psi,\delta}$ since $hD\ge nD^{1-1/n}$.
The bounded oscillation of $\phi(v)$ now gives $\mathcal M\le C_\psi g$.

At such maxima, $v-\psi\to0$ as $\lambda\to\infty$. Pass to a subsequence
with $(a,x)\to(a_*,x_*)$ and uniform spatial convergence by the trace
bound. The limit is $(1-a_*)\eta$-plurisubharmonic and touches $\psi$
from below at $x_*$. Thus $\eta_\psi(x_*)\ge a_* g$, so its largest
eigenvalue satisfies $(n-1)a_*\lambda_1\le K_2$ by \eqref{class-obstacle}.
This bounds $am$ in the limit and gives the assertion for $a\tr_g\mathcal M$
by bounded oscillation of the weight.

Finally, at a maximum of $(m-H_{\xi\bar\xi})/|\xi|_g^2-C_1p$,
the derivatives of $H$ and $|\xi|_g^2$ cost at most $C_\psi h$
since $m\le C_\psi$ and $h\ge nD^{-1/n}\ge c$. By
\eqref{class-variation} and \eqref{class-linear}, we get
$0\ge b(m-H_{\xi\bar\xi}-C_1p)+(C_1-C_\psi)h$.
Choose $C_1>C_\psi$.
\end{proof}

\subsection{The limit away from contact}
For fixed $\psi,\delta$, the bounds on $p,W$ give a uniformly
convergent subsequence $v\to V$ on $[0,1/2]\times X$ as $\lambda\to\infty$.
Then $0\le V\le\psi$, $|\partial V|_g\le C_\psi$ by the Laplacian
bound, and $V$ is decreasing and concave in $a$. Retain the notation
above with $v$ replaced by $V$, writing $Q$ for the density of the
absolutely continuous part of $1-V_{aa}$ relative to $da\,\eta^n$.
Set $\Omega_a=\{V(a,\cdot)<\psi\}$.

\begin{lemma}\label{class-limit}
For almost every $0<a<1/2$, we have $p\in H^1_0(\Omega_a)$, extended
by zero. On $\Omega_a$, the functions $V,p,Q$ are smooth in space and
\begin{equation}\label{class-free}
 \det_g W=\delta,\qquad Lp=-h,\qquad LQ=-|B|_W^2 .
\end{equation}
Almost everywhere on the product, $0\le p\le C$, $Q\ge1$ and
\begin{equation}\label{class-M}
 0<W\le\mathcal M:=W+PP^*/Q\le C_\psi g,\qquad
 \mathcal M\le H+C_\psi p\,g,\qquad a\mathcal M\le Cg ,
 \quad P=\partial p .
\end{equation}
\end{lemma}

\begin{proof}
For each $a$, the convex constraints $W\le C_\psi g$ and
$\det_g W\ge\delta$ pass to weak limits, so $W\ge c_{\psi,\delta}g$.
On compact cylinders in $\{V<\psi\}$, the exponential in
\eqref{class-pen} and its first spatial derivatives decay exponentially.
The interior estimates of \cite[Theorem~1.1]{TWWY} and Schauder
estimates give smooth spatial convergence there and $\det_g W=\delta$.

For $0<l<a$, the quotient $p_l=(V(a-l)-V(a))/l$ lies in $[0,C]$
and vanishes off $\Omega_a$. By continuity and truncation,
$p_l\in H^1_0(\Omega_a)$. Since $W(a-l)=W(a)+l(g+dd^cp_l)$,
concavity of $\log\det$ gives $Lp_l\ge-h$ on $\Omega_a$.
There $L$ is in divergence form relative to $W^n=\delta\eta^n$.
Testing with $(p_l-\epsilon)_+$ and sending $\epsilon\downarrow0$
gives $\int_{\Omega_a}|\partial p_l|_W^2\eta^n
\le\int_{\Omega_a}h p_l\eta^n\le C_{\psi,\delta}$.
Weak compactness gives $p\in H^1_0(\Omega_a)$ for almost every $a$
and $\partial p\in L^2$ on the product.

For fixed $\xi,\zeta$, the bounds in
Lemma~\ref{class-matrix} apply to $T$, which is affine in derivatives
of $v$. Pass to distributions with $1-V_{aa}$ in place of $Q$,
take absolutely continuous parts and maximize in $\zeta$,
using countable dense sets of $\xi,\zeta$. This proves \eqref{class-M}.

On each interior cylinder, the first difference quotients in $a$
solve uniformly elliptic equations obtained by averaging the
linearization of $\log\det$. By interior Schauder estimates
\cite[Chapter~6]{GT}, they converge smoothly in space for almost
every $a$, giving $Lp=-h$. Set $E_\pm=(W(a\pm l)-W(a))/l$.
By concavity and differentiation of $1-V_{aa}(\cdot,x)$
\cite[Theorem~6.9]{EG}, the nonnegative quotients
$q_l=(2V(a)-V(a+l)-V(a-l))/l^2$ tend to $Q-1$ almost everywhere
by Fubini's theorem. Taylor's formula gives
\[
 Lq_l=-\sum_\pm\int_0^1(1-t)|E_\pm|_{W+t l E_\pm}^2\,dt
       \longrightarrow -|B|_W^2 ,
\]
since $E_\pm\to\mp B$ smoothly in space. Convergence at one point
in each smaller ball and the interior Harnack and Schauder estimates
\cite[Chapters~6 and~8]{GT} give smooth local convergence of $q_l$.
A countable cover proves \eqref{class-free}.
\end{proof}

\subsection{Second minors and the estimate for \texorpdfstring{$pS$}{pS}}
We need $pS\le CQ$ in addition to $aS\le C$ and $a|\partial p|_g^2\le CQ$.
Fix $a$ as in Lemma~\ref{class-limit}. On $\Omega_a$, put
$G=\sigma_{2,g}(\mathcal M)$ and $F=G+pS/Q$. The second minors in
$G$ will cancel the terms in $hS$ and $\partial S$ in $L(pS/Q)$.
By \eqref{class-M},
\begin{equation}\label{class-contact}
 F\le C_\psi,\qquad F>K_2+1\quad\Longrightarrow\quad p\ge c_\psi>0 .
\end{equation}
Indeed, if $p\to0$, the inequality $0<\mathcal M\le\eta_\psi+C_\psi p\,g$
gives $\eta_\psi\ge0$ at any limit point. By monotonicity and
\eqref{class-obstacle}, $\limsup F\le K_2$.

\begin{lemma}\label{class-log}
On $\{F>K_2+1\}$, for $0<\epsilon<1$ we have
$L\log F\ge -Ch-C_{\psi,\epsilon}-\epsilon|\partial\log F|_W^2$
with $C$ independent of $\psi,\delta,\epsilon$.
\end{lemma}

\begin{proof}
Use $g$-normal coordinates with $W=\diag(w_1,\ldots,w_n)$ at the
point. Write $R=W^{-1}$, $r_i=w_i^{-1}$, $W_i=\partial_i W$ and
$\ell_i=Q_i/Q$. Let $e_i$ be the $i$th coordinate column.
For matrices, put $\langle A,B\rangle=\tr(AB^*)$ and let $L$ act
entrywise. Differentiating $\log\det W=\log\det g+\log\delta$
and $\tr(RB)=0$, and using $\partial_i W_{j\bar k}=\partial_j W_{i\bar k}$,
gives
\begin{equation}\label{class-raw}
 \begin{aligned}
 \sum_i r_i W_i e_i&=0,&
 LW&=\sum_i r_i W_i R W_i^*+dd^c\log\det g,\\
 LP&=\sum_i r_i W_i R B e_i,&
 -LQ&=|B|_W^2 .
 \end{aligned}
\end{equation}
To keep the positive squares together, set
\[
 \begin{gathered}
 Y_i=\partial_i P-\ell_iP,\qquad J_i=Be_i-\bar\ell_i P,\qquad
 U=[\,W^{1/2},\,P/\sqrt Q\,],\\
 K_i=[\,(W_i+Pe_i^*B/Q)W^{-1/2},\,Y_i/\sqrt Q\,],\qquad N_i=K_iU^* .
 \end{gathered}
\]
Thus $\mathcal M=UU^*$. Since $\partial_{\bar i}P=(B-I)e_i$, the
quotient rule and \eqref{class-raw} give
\begin{equation}\label{class-columns}
 \begin{aligned}
 \partial_i\mathcal M&=N_i-Pe_i^*/Q,\\
 L\mathcal M&=\sum_i r_i\left(K_iK_i^*
       +\frac{(J_i-e_i)(J_i-e_i)^*}{Q}\right)+dd^c\log\det g .
 \end{aligned}
\end{equation}
Indeed, the terms in $L(PP^*/Q)$ containing $LP$ and $LQ$ complete
the square with $W_iRW_i^*$, while the first derivatives give
$Q^{-1}(Y_iY_i^*+(J_i-e_i)(J_i-e_i)^*)$ in the $i$th summand.

Write $D_T=(\tr T)I-T$ and $d_i=S-w_i$. Let $\Lambda^2 U$ be the
matrix of second minors and $\mathcal D_i$ the coefficient of $t$
in $\Lambda^2(U+tK_i)$. Comparing the coefficients of $1,t,|t|^2$
in the Cauchy--Binet identity for $U+tK_i$, $t\in\C$, gives
\[
 \begin{aligned}
 G&=|\Lambda^2 U|^2,\qquad
 \langle\mathcal D_i,\Lambda^2 U\rangle=\tr(D_{\mathcal M}N_i),\\
 |\mathcal D_i|^2&=\tr(D_{\mathcal M}K_iK_i^*)+|\tr N_i|^2-|N_i|^2 .
 \end{aligned}
\]
Since $D_{\mathcal M}P=D_WP$, we have
$G_i=\langle\mathcal D_i,\Lambda^2 U\rangle-d_i p_i/Q$. Also,
\[
 LG=\tr(D_{\mathcal M}L\mathcal M)
    +\sum_i r_i\big(|\tr(\partial_i\mathcal M)|^2-|\partial_i\mathcal M|^2\big)
    +O(hG).
\]
The metric error is bounded by $ChG$ since
$\mathcal M D_{\mathcal M}\ge0$ has trace $2G$.
Inserting \eqref{class-columns} and bounding the curvature term
from $dd^c\log\det g$ by $C_\psi$ yields
\[
 LG\ge\sum_i r_i\big(|\mathcal D_i|^2+T_i/Q\big)-ChG-C_\psi ,
\]
where
\[
 T_i=(J_i-e_i)^*D_{\mathcal M}(J_i-e_i)
   -2\operatorname{Re}(\bar p_i\tr N_i-P^*N_i e_i)
   -\frac{|P|^2-|p_i|^2}{Q}.
\]
Put $D'=D_{\mathcal M}-D_W=(|P|^2 I-PP^*)/Q$. Expanding $N_i$ gives
\[
 \bar p_i\tr N_i-P^*N_i e_i
   =\bar p_i S_i-P^*W_i e_i-\overline{e_i^*D'Be_i}.
\]
As $D'P=0$, the last term cancels the mixed $D'$ term in $T_i$.
Using $e_i^*D'e_i=(|P|^2-|p_i|^2)/Q$, we get
\[
 T_i=J_i^*D_{\mathcal M}J_i+d_i-2d_iB_{i\bar i}
       +2\operatorname{Re}\big(\bar p_i(d_i\ell_i-S_i)+P^*W_i e_i\big).
\]
Now $D_{\mathcal M}\ge0$, $\sum_i r_i d_i=Sh-n$ and
$\sum_i r_i d_i B_{i\bar i}=-\tr B$. Hence \eqref{class-raw} gives
\begin{align*}
 LG\ge{}&\sum_i r_i|\mathcal D_i|^2-ChG-C_\psi\\
 &+\frac1Q\left(Sh-n+2\tr B+
          2\operatorname{Re}\sum_i r_i\bar p_i(d_i\ell_i-S_i)\right).
\end{align*}

Set $E_i=W_iW^{-1/2}-\ell_iW^{1/2}$. Taking the trace in
\eqref{class-raw} gives $LS\ge\sum_i r_i|W_iW^{-1/2}|^2-ChS-C$.
By \eqref{class-free},
\begin{align*}
 L(pS/Q)\ge{}&
  \frac pQ\sum_i r_i|E_i|^2+
  \frac{pS}{Q}|\ell|_W^2+\frac{pS}{Q^2}|B|_W^2-\frac{hS}{Q}\\
 &+\frac2Q\operatorname{Re}\sum_i r_i\bar p_i(S_i-S\ell_i)
   -Ch\,pS/Q-C .
\end{align*}
Adding cancels $Sh$ and $S_i$. Since $r_i(d_i-S)=-1$, the remaining
terms in $B,\ell$ are bounded below by
\[
 \frac{pS}{Q^2}|B|_W^2+\frac{pS}Q|\ell|_W^2+
 \frac2Q\operatorname{Re}(\tr B-P^*\ell)
 \ge -\frac S p-\frac{|P|^2}{pQ}\ge-C_\psi
\]
by $|\tr B|\le S|B|_W$, $|P^*\ell|\le\sqrt S\,|P|\,|\ell|_W$,
\eqref{class-M} and \eqref{class-contact}. Consequently,
\[
 LF\ge\mathcal E-ChF-C_\psi,\qquad
 \mathcal E=\sum_i r_i\left(|\mathcal D_i|^2+\frac pQ|E_i|^2\right).
\]
Finally,
\[
 F_i=\langle\mathcal D_i,\Lambda^2 U\rangle
        +\frac pQ\langle E_i,W^{1/2}\rangle+\frac{w_i p_i}{Q}.
\]
Since $P^*WP/Q^2\le C_\psi$, Cauchy--Schwarz gives
$|\partial F|_W^2\le(1+\epsilon)F\mathcal E+C_{\psi,\epsilon}$.
Combining with the bound for $LF$ proves the claim.
\end{proof}

\begin{proposition}\label{class-product}
For $0<\delta\le\delta_\psi$ sufficiently small, $pS\le CQ$ almost
everywhere, with $C$ independent of $\psi,\delta$.
\end{proposition}

\begin{proof}
On $\Omega_a$, set $Y=\log(F/(K_2+1))-AV$. Wherever $Y>0$, we have
$F>K_2+1$. By Lemma~\ref{class-log}, $LV=n-(1-a)h$ and
$|\partial V|_W^2\le C_\psi h$,
\[
 LY+|\partial Y|_W^2\ge
 (A/2-C-2\epsilon A^2 C_\psi)h-nA-C_{\psi,\epsilon}
 +(1-2\epsilon)|\partial Y|_W^2 .
\]
First choose $A$ large uniformly, then $\epsilon<1/2$ small for
$\psi$, and finally $\delta_\psi$ small using $h\ge n\delta^{-1/n}$.
The right side is then at least $h$.

The bounded function $z=(e^Y-1)_+$ satisfies
$Lz\ge h\,\mathbf1_{\{z>0\}}$ weakly, and $z>0$ implies $p\ge c_\psi$
by \eqref{class-contact}. Approximate
$\theta=\min(1,2p/c_\psi)\in H^1_0(\Omega_a)$ by compactly supported
$0\le\theta_j\le1$ in $H^1$ and almost everywhere. Testing against
$\theta_j^2 z$ and completing the square gives
\[
 \int_{\Omega_a}h\theta_j^2 z\,\eta^n
 \le\int_{\Omega_a}z^2|\partial\theta_j|_W^2\,\eta^n\longrightarrow0 ,
\]
since $z\partial\theta=0$ and $W$ is equivalent to $g$ for fixed
$\psi,\delta$. Thus $z=0$ and $pS\le(K_2+1)e^{AM}Q$ on $\Omega_a$.
Off $\Omega_a$, $p=0$ almost everywhere by Lemma~\ref{class-limit}.
\end{proof}

\subsection{From the obstacle to the Lipschitz estimate}
\begin{proof}[Proof of Theorem~\ref{bounded}(1.b)]
Fix $\psi$ and $\delta$ as in Proposition~\ref{class-product}.
In a coordinate ball, write $\eta=dd^c\rho_0$, $U=\rho_0+V(0,\cdot)$
and $N=2n$. For small $s>0$, put
\[
 Z(s,z)=\rho_0(z)+\max_{0<a\le1/2}
      \left\{V(a,z)-\frac{a^2}{2}-\frac{s^2}{4a}\right\}.
\]
Taking $a=s$ gives $0\le U-Z\le Cs$ since $0\le p\le C$.
We claim that in distributions, with the Euclidean Laplacian,
\begin{equation}\label{class-extension}
              \Delta_z Z+C_2 Z_{ss}\le0
\end{equation}
for a uniform $C_2>0$.

For small $s$, strict concavity gives a unique interior maximizer.
The one-sided derivatives give $a\le s^2/(4a^2)\le C+a$, keeping $a$
locally away from both endpoints. For smooth $V$, put $J=p+a$.
Differentiating $s=2a\sqrt J$ with $J_a=Q$ gives
\[
 -Z_{ss}=\frac{Q}{2(2J+aQ)},\qquad
 \Delta_z Z=\Delta_z(V+\rho_0)+\frac{4a\sum_i|p_i|^2}{2J+aQ}.
\]
Since $dd^c(V+\rho_0)=W+a g\ge0$, we have $\Delta_z(V+\rho_0)\le C(S+a)$.
By \eqref{class-M} and Proposition~\ref{class-product},
$(2J+aQ)(S+a)+a|\partial p|_g^2\le CQ$, proving \eqref{class-extension}.

For general $V$, convolve locally in $(a,z)$ with a nonnegative
smooth approximate identity of radius $l$, on a slightly larger
parameter interval. Write $V_l,p_l,S_l$ for the convolutions,
$Q_l=1-(V_l)_{aa}$ and $J_l=p_l+a$. The same localization holds.
Since the singular part of $1-V_{aa}$ is nonnegative, Jensen's
inequality and local comparability of $a,g$ with their translates give
\[
 aS_l\le C,\quad a|\partial p_l|_g^2\le C Q_l,\quad
 \Delta_z(V_l+\rho_0)\le C(S_l+a)+o(1).
\]
Moreover, $p_l S_l\le C Q_l+e_l$ with
$e_l=|p_lS_l-(pS)_l|\to0$ in local $L^1$, since $p,S$ are bounded
for fixed $\psi$. Thus the error in \eqref{class-extension} is at most
$o(1)+C e_l/(2J_l+aQ_l)$ at the maximizing parameter. For fixed $z$,
the change of variables $ds=(2J_l+aQ_l)\,da/\sqrt{J_l}$ makes this
error tend to zero in local $L^1$ since $J_l\ge a$ is bounded below
there. The maxima converge locally uniformly, proving the claim.

Center the chart at an arbitrary point. In an upper half-ball in
$\R^{N+1}$, put $y=(z,t)$ and $b_0=U(z)-Z(\sqrt{C_2}\,t,z)$.
Then $0\le b_0\le Ct$ and $\Delta_y b_0\ge\Delta_z U\ge0$.
In a ball $B=B_R(Re_{N+1})$ inside this half-ball, tangent to $t=0$,
solve $-\Delta_y\phi=\Delta_z U$ with zero boundary values.
The right side is bounded for fixed $\psi$. By comparison,
$0\le\phi\le Ct-b_0\le Ct$. Applying Fatou's lemma to the Green
representation of $\phi(\tau e_{N+1})/\tau$ as $\tau\downarrow0$,
the ball Poisson kernel \cite[Section~2.2.4]{Ev} gives
\[
 \frac1{|\mathbb S^N|R}\int_B
     \frac{2Rt-|y|^2}{|y|^{N+1}}\Delta_z U(z)\,dy\le C .
\]
Integrating over $|z|<t<2|z|$ for $|z|<R/5$ yields
$\int_{|z|<R/5}|z|^{1-N}\Delta_z U(z)\,dz\le C$.
This bound is uniform in the center. By the Newton kernel comparison
in Section~\ref{potential-conclusion}, $V(0,\cdot)$ is uniformly
Lipschitz. Indeed, $G_t(r)\le r^{1-N}$ for $\beta=0$, and $\Delta_z U$
has bounded density for fixed $\psi$.

Return to $\psi_j$. For $\tau_j\downarrow0$ in $(0,1)$, choose
$\delta_j<\tau_j^n/2$ as in Proposition~\ref{class-product}
and denote the limit by $V_j$. Since $w\ge0$, the function
$w_j^-=(1-\tau_j)w-\|\psi_j-w\|_\infty$ satisfies $w_j^-\le\psi_j$
and $\eta_{w_j^-}\ge\tau_j\eta$. At a maximum of $w_j^--v(0,\cdot)$,
the shifted $v(0,\cdot)$ is an upper test, so $W\ge\tau_j g$ there.
By \eqref{class-pen}, $\max_X(w_j^--v(0,\cdot))
\le-\lambda^{-1}\log(\tau_j^n-\delta_j)$. Letting $\lambda\to\infty$
gives $w_j^-\le V_j(0,\cdot)\le\psi_j$. Thus $V_j(0,\cdot)\to w$
uniformly, and the Lipschitz bound passes to $w$ and hence to $u$.
\end{proof}

\section{Sharpness and the critical counterexample}\label{examples}
We use one family of powers for all noncritical exponents, including
bounded densities. At the crossing, we use a logarithmic profile.
The construction is local, but the examples must work for any
prescribed closed $k$-positive background. We first arrange a ball
on which the background is exactly flat.

\begin{lemma}\label{flat-patch}
Given $x_0\in X$ and a holomorphic chart centered there, there is a
smooth real $\varphi$ supported in the chart such that
$\chi'=\chi+dd^c\varphi\in\Gamma_k(\omega)$ everywhere and
$\chi'=dd^c|x|^2$ near $x_0$. If $\chi$ is Kähler, $\chi'$ may also
be taken Kähler.
\end{lemma}

\begin{proof}
On a fixed ball $B_R$ compactly contained in the chart, write
$\chi=dd^c\rho$ with $\rho(0)=0$ and $d\rho(0)=0$.
Put $\beta=dd^c|x|^2$, $F=|x|^2-\rho$ and let
$0\le\eta\le1$ be smooth, equal to zero on $(-\infty,0]$ and
one on $[1,\infty)$. For $L>1$, set
\[
 \eta_L(x)=\eta\left(\frac{\log(R/|x|)}{L}\right),\qquad
 \varphi=\eta_L F ,
\]
with $\eta_L(0)=1$ and zero extension of $\varphi$ outside $B_R$.
Since $|D^j\eta_L|\le C/(L|x|^j)$ for $j=1,2$ and
$|F|+|x||DF|\le C|x|^2$, we have
\[
 \chi'=(1-\eta_L)\chi+\eta_L\beta+E_L,\qquad
 \|E_L\|_{C^0}\le C/L .
\]
The segments joining $\chi(x)$ to $\beta(x)$ over $\overline B_R$
stay uniformly inside $\Gamma_k(\omega)$ by convexity and compactness.
Choose $L$ large and fixed. The error preserves strict $k$-positivity
and $\chi'=\beta$ on $B_{Re^{-L}}$. For Kähler $\chi$, the same
argument works in $\Gamma_n(\omega)$.
\end{proof}

The distinction between $k$-positivity and positivity matters here.
When $\chi$ is Kähler the examples can be chosen $\chi$-plurisubharmonic.
For $k<n$, this is impossible in general. On a product of elliptic curves
with flat factor forms $\beta_i$, take $\omega=\sum\beta_i$ and
$\chi=\sum_{i<n}\beta_i-\varepsilon\beta_n$, $0<\varepsilon<(n-k)/k$.
Then $\sigma_j=\binom{n-1}j-\varepsilon\binom{n-1}{j-1}>0$ for $j\le k$,
but $\int_X\chi_u\wedge\beta_1\wedge\cdots\wedge\beta_{n-1}
=-\varepsilon\int_X\beta_1\wedge\cdots\wedge\beta_n<0$ by closedness.

\subsection{A common power model away from the crossing}
For $p<p_*$, we use a radial potential. For $p>p_*$, we single out
one complex direction as in \cite[Example 4.6]{DPZ}. We add a
tangential term to keep the density bounded away from zero when
$p=\infty$. Recall $\alpha_p$ and $p_*$ from
\eqref{exponents}. In this construction, $b$ denotes a power.
Set $d=n-1$. Take $n/k<p<\infty$ with $p\ne p_*$, or $p=\infty$ with
$k\ge3$ and $\alpha_\infty=2/k$. Fix $\alpha_p<\alpha\le1$.
For integers $a\ge1$, define
\[
 b_p(a)=\frac{1+(k-1)/a-(1+d/a)/p}{k}.
\]
For $p<p_*$, use $a=1$, so $2b_p(1)=\gamma_0$.
For $p>p_*$, take $a$ large enough that $1/a<b_p(a)<\alpha/2$,
since $2b_p(a)\to 2(1-1/p)/k$. For finite $p$, choose
$b_p(a)<b<\alpha/2$, and for $p=\infty$, put $b=b_\infty(a)$.
In coordinates $(z,w)\in\C\times\C^d$, let
\[
 R=|w|^2,\qquad S=\varepsilon^2+|z|^2+R^a,\qquad
 V_\varepsilon=S^b+1_{\{a>1\}}R S^{b-1/a}.
\]
At the origin, set $V_0(0)=0$.

For $S>0$, the complex Hessian satisfies
\[
 cD\le\mathcal H V_\varepsilon\le CD,\qquad
 D=\diag(S^{b-1},S^{b-1/a}I_d).
\]
Since $S$ is a sum of squared holomorphic moduli, $\log S$ is psh
and $dd^cS^b\ge b^2 S^{b-1}dd^cS$. This is positive definite when
$a=1$ or $w\ne0$. For $a>1$, the psh term $RS^{b-1/a}$
has logarithm $\log R+(b-1/a)\log S$ and supplies the missing
block $S^{b-1/a}I_d$ at $w=0$ \cite[Chapter~I, Section~5]{Dem}.
Thus the Hessian is uniformly positive and bounded on the compact
set $S=1$, $\varepsilon\ge0$.

For $D_\lambda=\diag(\lambda,\lambda^{1/a}I_d)$ and $x=(z,w)$,
differentiate $V_{\lambda\varepsilon}(D_\lambda x)=\lambda^{2b}V_\varepsilon(x)$
at fixed $\lambda$ to get
\[
 \mathcal H V_\varepsilon(x)=
 \lambda^{-2b}D_\lambda^*(\mathcal H V_{\lambda\varepsilon})(D_\lambda x)D_\lambda .
\]
Taking $\lambda=S^{-1/2}$ brings the point to $S=1$ and gives
$\lambda^{-2b}D_\lambda^*D_\lambda=D$.

Set $E=kb-1-(k-1)/a$. On a small ball with $S\le1$, separate the
minors according to whether they contain the $z$ direction. Then
\[
 \frac{(dd^cV_\varepsilon)^k\wedge\omega^{n-k}}{\omega^n}
 \asymp\sigma_k(D)=\binom d{k-1}S^E+\binom dk S^{E+1-1/a}\asymp S^E.
\]
For $p=\infty$, we have $E=0$, giving both density bounds.
For finite $p$, put $S_0=|z|^2+R^a$ and $D_a=1+d/a$. Scaling by
$D_{\sqrt t}$ gives $|\{S_0<t\}|=C_a t^{D_a}$ for small $t$.
Since $pE+D_a=kp(b-b_p(a))>0$, the layer-cake formula
\cite[Chapter~1]{Graf} gives the common $L^p$ majorant
$C(1+S_0^{\min(E,0)})$.

Use Lemma~\ref{flat-patch} with $\chi'=dd^c\rho$,
$\rho=|z|^2+|w|^2$, on the ball. Choose $\delta>0$ with
$\rho\ge5\delta$ near its boundary and then $\tau>0$ with
$\tau V_\varepsilon\le\delta$ for small $\varepsilon$.
On the ball, use Demailly's regularized maximum
\cite[Chapter~I, Lemma~5.18]{Dem} with both smoothing radii $\delta/4$,
\[
 u_\varepsilon=\varphi-\rho+
     \max_{\rm reg}\{\rho,2\delta+\tau V_\varepsilon\},
\]
and put $u_\varepsilon=\varphi$ outside. For $\varepsilon>0$,
$\chi_{u_\varepsilon}$ equals $\tau dd^cV_\varepsilon$ on
$\rho\le\delta$ and $\chi'$ near the boundary. The transition lies in
$3\delta/2\le\rho\le7\delta/2$, where the two branches have uniformly
positive complex Hessians and bounded $C^2$ norms. The regularized
maximum preserves their common lower bound, and its smoothing radii
are fixed. Hence the density estimates persist globally.

The potentials converge uniformly on $X$ and smoothly off the origin.
Dominated convergence and Lemma~\ref{two-forms} identify the limiting
measure. After normalization,
$u_0(r,0)-u_0(0,0)=\tau r^{2b}-r^2+\varphi(r,0)-\varphi(0,0)
=\tau r^{2b}+O(r)$. Since $2b<\alpha\le1$, the Hölder quotient
of order $\alpha$ diverges.
This proves the sharpness assertions in Theorem~\ref{regular} and
Theorem~\ref{bounded}(2).

\subsection{A logarithmic model at the crossing}
Let $k<n$, $p=p_*=(n-1)/(k-1)$, and put $d=n-1$, $q=p/(p-1)$.
Recall from Theorem~\ref{critical} that
$\gamma=\gamma_*=2/(kq)$ and $\beta_s=(k-1-1/s)/k$ for
$1/(k-1)<s\le\infty$. We first build a smooth local potential whose
density has bounded $L^{p,s}$ norm, while an increment across a distance
$r$ is of order $r^\gamma\log(1/r)^{\beta_s}$. A sequence of these
potentials will give one global counterexample.

On the unit ball in $\C\times\C^d$, write $\zeta=(z,w)$ and $R=|w|$.
For $r=e^{-L}$ with $L$ large, put $c_L=r^\gamma L^{\beta_s}$ and set
\begin{equation}\label{localmodel}
 W=c_L\log(|z|^2+A(w)),\qquad A(0)=r^2,\qquad
 W(r,0)-W(0,0)=c_L\log2 .
\end{equation}
Here $W$ denotes a local potential. We choose $A$ so that $W$ is
smooth and plurisubharmonic (psh). Put $v=\sqrt A$.
For a positive function $\rho$ and $0<\epsilon\le1$, assume
\begin{equation}\label{width}
 v\le C\rho,\qquad |\nabla^j A|\le C\epsilon A/\rho^j
 \quad (j=1,2).
\end{equation}
Let $F=\sigma_k(\ddc W)$ be the flat density up to normalization.
For $D=|z|^2+A$ and $\theta=A/D$, differentiation gives
\[
 W_{z\bar z}=c_L\theta^2/v^2,\qquad
 0\le W_{w_i\bar w_i}=c_L\left(\frac{A_{i\bar i}}D-\frac{|A_i|^2}{D^2}\right)
 \le C c_L\epsilon\theta/\rho^2 .
\]
By Hadamard's inequality, the minors containing $z$ contribute at
most $C c_L^k\epsilon^{k-1}\theta^{k+1}/(v^2\rho^{2(k-1)})$,
and the remaining ones at most $C c_L^k\epsilon^k\theta^k/\rho^{2k}$.
Since $\theta,\epsilon\le1$ and $v\le C\rho$, we obtain
\begin{equation}\label{modelbound}
       F\le \frac{C c_L^k \epsilon^{k-1}}{\rho^{2(k-1)}v^2}
                      (1+|z|^2/v^2)^{-k}.
\end{equation}

Take $b=\sqrt r$, $\rho=b+R$ and
$t=\log(1+R^2/b^2)$. Choose $a>1$ with $a(1-1/p)>k-1$ and an
integer $M>\max(a,2)$. Set $T=(1-2/M)L$. Use a smooth convex
increasing $G$ with $G(0)=0$ and derivative
\[
 G'(t)=\frac{a}{1+\kappa(T-t)},
\]
where $\kappa$ is a smooth nondecreasing rounding of the positive
part, equal to zero below $-1$ and to the identity above $1$.
In particular, up to a uniformly bounded additive error,
\[
 G(t)=
 \begin{cases}
 a\log[(T+1)/(T+1-t)],&0\le t\le T,\\
 a\log(T+1)+a(t-T),& t\ge T .
 \end{cases}
\]
Take $A=r^2 e^{G(t)}+R^{2M}$. By the convex composition rule
\cite[Chapter~I, Section~5]{Dem} applied to the psh functions
$\log|z|^2$, $2\log r+G(t)$ and $M\log R^2$, the logarithm of
the sum of their exponentials is psh. Thus $W$ is psh and, since
$A\ge r^2$, smooth. Set
$\epsilon=(1+(T-t)_+)^{-1}$. We verify \eqref{width}, namely
\[
   v\le C\rho,\qquad |\nabla^j A|\le C \epsilon A/\rho^j,\quad j=1,2.
\]
Indeed, $G'+|G''|\le C\epsilon$ and $|\nabla^j t|\le C\rho^{-j}$ for $j=1,2$.
For $A_1=r^2e^{G(t)}$, we have
\[
 \frac{\nabla A_1}{A_1}=G'\nabla t,\qquad
 \frac{D^2 A_1}{A_1}=G'D^2t+(G''+(G')^2)\nabla t\otimes\nabla t .
\]
Thus $\rho^j|\nabla^j A_1|\le C\epsilon A_1$ for $j=1,2$.
For $R\ge b$ and $t\le T$, use $R^2=r(e^t-1)$ to get
\[
 \rho^j|\nabla^j R^{2M}|\le C R^{2M}
 \le Cr^2 e^{-M(T-t)}\le C'\epsilon r^2 .
\]
For $R<b$, the same left side is at most
$Cb^{2M}=Cr^2 e^{-(M-2)L}\le C'\epsilon r^2$.
For $t\ge T$, we have $R\ge b$ and $\epsilon=1$, so the bound is
$C R^{2M}\le C A$.

It remains to control $v=\sqrt A$. For $t\le T$, we have
$\sqrt{A_1}\le C r L^{a/2}\le Cb$. For $t>T$, use
$e^t\le2R^2/r$ and $e^{-T}=r^{1-2/M}$ to get
\[
 A_1\le C r^2 L^a e^{a(t-T)}
 \le C L^a r^{2-2a/M}R^{2a}\le C'R^2 .
\]
The last inequality uses $M>a>1$ and $R\le1$.
Finally, $R^M\le R$, proving \eqref{width}.

We use the ball $R\le b$ and bands $2^i b\le R\le 2^{i+1}b$
up to $R=1$. On each, $\epsilon,\rho,v$ are comparable to their values
at the outer radius (use $G'\le a$ and $\osc t\le\log4$ on one band). Take the complete last band
when estimating volume. Index the inner ball by $i=-1$.
Use subscripts for values at the outer radius. Since $v$ is nondecreasing,
\[
 B_i=v_i^2\rho_i^{2d},\qquad
 B_{i+1}/B_i\ge (\rho_{i+1}/\rho_i)^{2d}\ge(3/2)^{2d}.
\]
In \eqref{modelbound}, the factor $\rho_i^{2d/p}$ from the volume
cancels the tangential denominator
because $d/p=k-1$. We also have $k\gamma=2/q$.
Therefore
\begin{align*}
 \frac{c_L^k\epsilon_i^{k-1} B_i^{1/p}}
      {\rho_i^{2(k-1)}v_i^2}
 &=c_L^k\epsilon_i^{k-1}\rho_i^{2d/p-2(k-1)}v_i^{-2+2/p}\\
 &=(c_L/r^\gamma)^k\epsilon_i^{k-1}(v_i/r)^{-2/q}.
\end{align*}
We claim that this is bounded by $C H$, where
$H=(c_L/r^\gamma)^k L^{-(k-1)}$.
Indeed, $v/r\ge e^{G(t)/2}$. When $t\le T$ this gives
\[
 \epsilon^{k-1}(v/r)^{-2/q}
 \le C (1+T)^{-a/q}(1+T-t)^{a/q-k+1}
 \le C L^{-(k-1)}.
\]
The last inequality follows from $a/q>k-1$ and $1+T\asymp L$.
For $t\ge T$, we have $\epsilon=1$ and
$G(t)\ge a\log(1+T)-C$, giving the smaller upper bound
$C L^{-a/q}$.

In the normal disk $|z|\le v_i$ and the successive annuli
$|z|\asymp 2^j v_i$, $j\ge0$, the volume is bounded by
$C2^{2j}B_i$ and the height by $C2^{-2kj} H B_i^{-1/p}$.
For each $j$, sum only over $B_i\le(C2^{-2kj}H/\lambda)^p$.
Geometric growth bounds their sum by a constant times that cutoff.
Therefore
\[
 |\{F>\lambda\}|\le C(H/\lambda)^p
     \sum_{j\ge0}2^{(2-2kp)j}\le C'(H/\lambda)^p.
\]
Also $\|F\|_\infty\le H\exp(C L)$ since $v\ge r$ and $\rho\ge b$.
For $0<s<\infty$, integrating
$t^{1/p}F^*(t)\le CH\min(1,t^{1/p}e^{CL})$ in $L^s(dt/t)$ up to
the volume of the unit ball gives $\|F\|_{p,s}\le C_s H L^{1/s}$.
The weak estimate gives the same bound for $s=\infty$. Since
$HL^{1/s}=L^{k\beta_s-(k-1)+1/s}=1$, we obtain $\|F\|_{p,s}\le C$.

\subsection{Summing the critical examples}
On a fixed outer annulus $c\le|\zeta|\le1$,
$|z|^2+A\ge |z|^2+R^{2M}\ge c'>0$. For $t\le T$, the derivative
bounds for $A_1$ give $|\nabla^j A_1|\le C r^2 L^a b^{-j}$
for $j\le2$. For $t>T$, use $A_1\le CR^2$ and $\rho\ge R$.
Thus $W$ and its first two derivatives are $O(c_L)$ on the
annulus. On the whole unit ball,
$\|W\|_\infty\le C c_L(1+L)\to0$ because $A\ge r^2$.

Apply Lemma~\ref{flat-patch} to obtain a flat ball for
$\chi'=\chi+dd^c\varphi\in\Gamma_k(\omega)$.

In unit coordinates, take a smooth convex nondecreasing $G_0$
constant for $s\le1/16$ and equal to $s$ for $s\ge1/4$. Let
$\vartheta=1$ on $|\zeta|\le5/8$ and $\vartheta=0$ on $|\zeta|\ge3/4$
be a smooth cutoff. The total potential is
\[
              G_0(|\zeta|^2)+\vartheta W.
\]
It is psh where $\vartheta=1$ and strictly psh on the transition for
large $L$, by the derivative bounds there. Its inner density is a
constant multiple of $F$ and its density on the remaining fixed
annulus is bounded. In a coordinate ball of physical radius $h$
and center $x_0$ in the flat patch, add to $\varphi$ the function
\[
 h^2\big(G_0(|\zeta|^2)-|\zeta|^2+\vartheta(\zeta)W(\zeta)\big),
 \qquad \zeta=(x-x_0)/h,
\]
extended by zero. In physical coordinates, the Hessian has the
same eigenvalues relative to the flat form as on the model ball.
On the flat patch, the constructed total form is semipositive. Off
the patch, it equals $\chi'\in\Gamma_k(\omega)$. Since $\omega$ and
the flat form $\chi'$ are uniformly comparable on the patch, wedging its $k$th
power against $\omega^{n-k}$ and dividing by $\omega^n$ changes the
model density by at most a fixed factor.

Place disjoint balls $B_j$ of radii $h_j=2^{-j-3}h_0$ at
$x_j=2^{-j}h_0e_1$ in the flat patch for $j\ge1$ and small $h_0$.
They accumulate only at zero. Use $L=L_j$ on $B_j$ and write $f$
for the resulting density. Rescaling gives
$\|f1_{B_j}\|_{p,s}\le C h_j^{2n/p}$. By subadditivity of the
maximal rearrangement and \cite[(1.5)]{EO}, with $a=\min(1,s)$,
\[
 \left\|\sum_j f1_{B_j}\right\|_{p,s}^a
 \le C\sum_j\|f1_{B_j}\|_{p,s}^a
 \le C'\sum_j h_j^{2na/p}<\infty .
\]
This includes $s=\infty$. Off the balls, the density is bounded.
The added potentials have norms $O(h_j^2)$, so the partial sums
converge uniformly. Their densities converge in $L^1$ by the same
tail estimate and $p>1$. Lemma~\ref{two-forms} therefore identifies the
limiting measure with $f\,dV$. Subtract the minimum of the limit.

Choose $L_j=\exp(j^3+L_0)$ with $L_0$ sufficiently large.
Then $|\log h_j|=O(j)=o(L_j)$ and
$\log(h_j^{2-\gamma}L_j^{1/j})=(2-\gamma)\log h_j+j^2+L_0/j\to+\infty$.
Write $\Delta u_j$ for the increment of $u$ from the center of
$B_j$ to the point with scaled coordinates $(e^{-L_j},0)$.
Its distance from the center is $r_j\asymp h_j e^{-L_j}$.
By \eqref{localmodel} and smoothness of $\varphi$,
\[
 \Delta u_j=h_j^2(c_{L_j}\log 2-e^{-2L_j})+O(h_j e^{-L_j}).
\]
Since $\gamma_*<1$, the errors are $o(h_j^2 c_{L_j})$ and
$\log(e/r_j)\sim L_j$. For every $\eta<\beta_s$ and all sufficiently
large $j$, we obtain
\[
 \frac{|\Delta u_j|}{r_j^{\gamma_*}\log(e/r_j)^\eta}
 \ge c h_j^{2-\gamma_*} L_j^{\beta_s-\eta}
 \ge c h_j^{2-\gamma_*} L_j^{1/j}\longrightarrow\infty .
\]
Taking $s=p_*$ gives \eqref{notpower} since $L^{p_*,p_*}=L^{p_*}$
and $\beta_{p_*}>0$. This proves Theorem~\ref{critical}(2).

\vspace{1cm}

\begin{acknowledge}
    The authors are grateful to Prof Bin Zhou for helpful discussions. 
\end{acknowledge}

\begin{aiuse}
    The authors formulated the problem, identified its motivation, and developed the
initial proof strategy. ChatGPT and Gemini were used
to check the proofs, find related
references, and suggest improvements to the exposition. The authors take full
responsibility for all the mathematical arguments and the
final text.
\end{aiuse}

\end{document}